\documentclass[12pt]{amsart}

\usepackage[a4paper,margin=27mm]{geometry}
\usepackage{amsmath,amssymb,amsthm,mathrsfs}
\usepackage{enumitem}
\usepackage{booktabs}
\usepackage{hyperref}

\numberwithin{equation}{section}
\setlist[enumerate]{label=\upshape(\arabic*),font=\upshape}
\hypersetup{
  colorlinks=true,linkcolor=blue,citecolor=blue,urlcolor=blue,
  pdftitle={Structure of Riemannian Manifolds with Parallel Cubic Form
    and Constant Affine Curvature},
  pdfauthor={Shimpei Kobayashi},
  pdfsubject={Structure theory of Riemannian manifolds with parallel
    cubic form and constant affine curvature},
  pdfkeywords={Jordan algebra, parallel cubic form, projectively flat
    connection, Hessian structure, statistical manifold}
}

\newcommand{\R}{\mathbb R}

\newcommand{\tr}{\operatorname{tr}}
\newcommand{\id}{\operatorname{id}}
\newcommand{\Herm}{\operatorname{Herm}}

\theoremstyle{plain}
\newtheorem{theorem}{Theorem}[section]
\newtheorem{proposition}[theorem]{Proposition}
\newtheorem{lemma}[theorem]{Lemma}
\newtheorem{corollary}[theorem]{Corollary}

\newtheorem{introthm}{Theorem}

\newtheorem{introcor}[introthm]{Corollary}

\theoremstyle{definition}

\newtheorem{example}[theorem]{Example}

\theoremstyle{remark}
\newtheorem{remark}[theorem]{Remark}

\title[Parallel cubic forms and Jordan algebras]
{Structure of Riemannian manifolds with parallel\\
cubic form and constant affine curvature}
\author[S.~Kobayashi]{Shimpei Kobayashi}
\address{Department of Mathematics, Hokkaido University,
Sapporo 060-0810, Japan}
\email{shimpei@math.sci.hokudai.ac.jp}
\thanks{The author is partially supported by JSPS KAKENHI Grant Number
JP22K03304.}
\date{November 21, 2026}
\subjclass[2020]{Primary 53B12; Secondary 53B10, 53A15, 17C20, 17C55, 53C35}
\keywords{Statistical manifold, constant affine curvature,
projectively flat connection, parallel cubic form, Hessian structure,
Jordan algebra, symmetric cone, Calabi product}

\begin{document}
\begin{abstract}
We study Riemannian manifolds with a Levi--Civita parallel cubic form
whose associated connection has constant affine curvature, equivalently
is projectively flat.  We show that their local structure is governed
by metrised Jordan algebras, through a Hessian extension constructed
directly from the metric and the cubic form.  For positive curvature
this requires a classification of Lorentzian metrised Jordan algebras
with timelike unit, which we obtain without using the classification of
real simple Jordan algebras.  Globally, every complete example is a
quotient of an explicit symmetric model, and every model has compact
quotients.  For nonzero curvature the metric is often a nontrivial Riemannian
product, while the cubic form admits no compatible splitting; this
explains the Calabi product intrinsically.  As consequences we recover
the extrinsic classifications of Hu--Li--Vrancken, Hildebrand, and
Cheng--Hu--Moruz.
\end{abstract}

\maketitle

\section{Introduction}
Riemannian metrics with a parallel tensor field, equivalently
torsion-free $G$-structures for a subgroup $G\subset O(n)$, impose strong
restrictions on the geometry; Kähler metrics and metrics with holonomy
$G_2$, defined by a parallel alternating $3$-form, are well-known
examples.  In this paper we consider Riemannian
manifolds with a parallel cubic form whose natural torsion-free affine
connection has constant affine curvature.  In this case the restriction
is especially strong: the metric is locally symmetric.  We classify such
manifolds locally by means of metrised Jordan algebras, and we describe
the complete ones as quotients of explicit symmetric models.  When the
affine curvature vanishes, the structure is Hessian and the Jordan
algebra is visible directly in the tangent spaces.  In contrast, when
the affine curvature is nonzero, the Jordan algebra appears only after
adjoining one dimension.

Let $(M,g)$ be a connected Riemannian manifold of dimension $n\ge2$, and
let $C$ be a totally symmetric cubic form on $M$.  Define $K$ by
$g(K_XY,Z)=-\tfrac12C(X,Y,Z)$ and put $\nabla=\nabla^g+K$, where
$\nabla^g$ is the Levi--Civita connection.  Then $\nabla$ is torsion-free
and $\nabla g=C$, so $(g,\nabla)$ is a statistical structure, and every
statistical structure arises in this way.  Such structures are induced
on nondegenerate affine hypersurfaces, where $C$ is the cubic form of
affine differential geometry \cite{NomizuSasaki1994}.

We assume that the cubic form is parallel, $\nabla^gC=0$, and that
$\nabla$ has constant affine curvature:
\begin{equation}\label{eq:intro-curvature}
 R^\nabla(X,Y)Z=\kappa\{g(Y,Z)X-g(X,Z)Y\},
 \qquad \kappa\in\R\text{ constant}.
\end{equation}
Under the parallelism assumption, constant affine curvature is
equivalent to projective flatness.  This equivalence, including
dimension two, follows from \cite[Theorem~2.6]{KobayashiOhno2022} and is
recalled in Theorem~\ref{thm:constant-curvature}.  Parallelism of $C$ alone restricts only the
holonomy, and it is satisfied trivially by $C=0$ on every Riemannian
manifold.  The curvature condition is what ties the cubic form to the
metric: together with
$\nabla^gC=0$ it gives
\[
 R^g(X,Y)=\kappa\,(X\wedge Y)-[K_X,K_Y],
\]
where $(X\wedge Y)Z=g(Y,Z)X-g(X,Z)Y$, so $(M,g)$ is locally symmetric and $K$ is invariant under local
transvections (Proposition~\ref{prop:local-symmetry}).

For $\kappa=0$ the Jordan algebra is given by the Hessian--Jordan
correspondence \cite[Theorem~3.9]{Hildebrand2014}, and its
positive-definite unital models are the symmetric cones
\cite{FarautKoranyi1994}.  For $\kappa\ne0$ we adjoin one direction.
On $\R\times M$, with $e=\partial_t$, set
\begin{equation}\label{eq:intro-extension}
 \bar g=-\kappa^{-1}dt^2+g,\qquad
 L_e=\id,\qquad L_XY=K_XY-\kappa g(X,Y)e.
\end{equation}
Proposition~\ref{prop:signed-extension} shows that
$\bar D=\nabla^{\bar g}+L$ is flat, that $L$ is parallel, and that this is
the unique parallel metrically associative unital extension inducing
$(g,K)$; the original structure is the section $e^\perp$.  The extension
agrees locally with that of Mizuhara and Shima
\cite[Theorem~3]{MizuharaShima1999} (Appendix~\ref{app:Shima}), but we
do not use their construction.  Since $g$ is positive definite, the extension
is positive definite when $\kappa<0$ and of index one with timelike unit
when $\kappa>0$.  This gives the local structure.

\begin{introthm}[Local structure]
\label{thm:intro-classification}
Let $(M,g,\nabla)$ satisfy $\nabla^gC=0$ and \eqref{eq:intro-curvature}.  When $\kappa\ne0$,
normalize $\kappa$ to $-1$ or $1$ by simultaneous homothety of $(g,C)$.
With this convention, the following alternatives classify the structures
up to local isomorphism preserving $g$ and $\nabla$.
\begin{enumerate}
\item If $\kappa=0$, the Hessian structure is determined by a
positive-definite metrised Jordan algebra
\[
                         Z\oplus J_1\oplus\cdots\oplus J_k,
\]
where $Z$ has zero product and the $J_i$ are simple Euclidean Jordan
algebras, with $\dim Z+\sum_i\dim J_i=n\ge2$.  Its local model is the
Hessian product of the corresponding Euclidean and symmetric-cone germs.

\item If $\kappa=-1$, the extension is the Hessian product associated with
\[
                            \bar J=J_1\oplus\cdots\oplus J_k,
\]
where the $J_i$ are simple Euclidean Jordan algebras.  Their units have
squared lengths
\[
               q_i=\lVert e_i\rVert^2>0,\qquad \sum_iq_i=1.
\]
The original manifold is locally isomorphic to a leaf orthogonal to the
total unit $e=\sum_i e_i$ in the Hessian model of $\bar J$.  In the
factor coordinates of the model, explained in
Section~\ref{subsec:classification-proof}, these leaves are
\begin{equation}\label{eq:intro-weighted-level}
                         \sum_i\sqrt{q_i}\,t_i=c.
\end{equation}
The unordered factor types and their weights are complete local
invariants.

\item If $\kappa=1$, the extension is associated with
\[
                         \bar J=J_-\oplus J_1\oplus\cdots\oplus J_k,
\]
where the $J_i$ are simple Euclidean Jordan algebras and the unique
index-one factor $J_-$ is one of the following unital algebras:
\[
\begin{aligned}
 \mathcal S^-(E)&=\R e_-\oplus E,
 &x\circ y&=-(x,y)_E e_- \quad(x,y\in E),\\
 \mathcal P(W)&=\R e_-\oplus W\oplus\R u,
 &w\circ z&=B_W(w,z)u,\quad u\circ u=u\circ W=0.
\end{aligned}
\]
Here $(E,(\,,\,)_E)$ and $(W,B_W)$ are Euclidean and may have dimension zero.  The
associative metrics are specified in
\eqref{eq:negative-spin-metric}--\eqref{eq:parabolic-metric}.  If
\[
       q_-=-\bar g(e_-,e_-)>0,\qquad q_i=\bar g(e_i,e_i)>0,
\]
then $q_--\sum_iq_i=1$.  The original manifold is locally isomorphic to
a leaf orthogonal to the total unit in the Hessian model of $\bar J$; in
factor coordinates these leaves are the signed radial sections
\begin{equation}\label{eq:intro-positive-level}
                    -\sqrt{q_-}\,t_-+\sum_i\sqrt{q_i}\,t_i=c.
\end{equation}
The factor types and the $k$ positive weights $q_i$ are complete local
invariants, except that $\mathcal S^-(\R)$ has the additional invariant
$|r|/q_-\in[0,\infty)$, where $r=\bar g(e_-,v)$ for a unit vector
$v\in E$.
\end{enumerate}
In the nonzero branches the section carries $K_XY=P_{e^\perp}(X\circ Y)$.
Every listed model occurs, and local isomorphisms correspond exactly to
isometric isomorphisms of the metrised Jordan algebras.
\end{introthm}

The positive branch rests on Theorem~\ref{thm:lorentz-jordan-factors},
which classifies unital Lorentzian metrised Jordan algebras with
timelike unit, including their associative metrics and all
non-semisimple parabolic factors $\mathcal P(W)$.  Its proof is direct
and does not use the classification of real simple Jordan algebras: a
single trace lemma, Lemma~\ref{lem:algebraic-trace-obstruction}, treats
both the simple Lorentzian factors and the apolar case, and the
non-simple factors are obtained from an isotropic ideal.  The continuous
parameter spaces are recorded in Remark~\ref{rem:moduli}.

The parabolic factors appear only in the positive branch.  The simplest
example is the following.  Take
$\bar J=\mathcal P(W)$ with $q_-=1$ and $\dim W=n-1$.  Then $a=e_-+u$ is
a unit vector orthogonal to the unit, $e^\perp=\R a\oplus W$, and the
tangential product is
\[
 K_aa=2a,\qquad K_aw=w,\qquad K_wz=B_W(w,z)\,a\qquad(w,z\in W).
\]
Since $\mathcal P(W)$ is associative, $(M,g)$ is flat, while
$\nabla=\nabla^g+K$ has affine curvature $1$.  Its centro-affine
realization is the exceptional model \eqref{eq:CHM-exceptional-model} of
Cheng--Hu--Moruz.  In the negative branch, by contrast, the direct sum of
two simple factors gives a Calabi product, and the ratio of the two
weights becomes its Calabi parameter
(Proposition~\ref{prop:Calabi-coordinates}).

Since $(M,g)$ is locally symmetric and the transvections preserve $K$,
the local models extend to complete simply connected ones.  This gives
the global structure.

\begin{introthm}[Global structure]
\label{thm:intro-global}
Let $(M,g,\nabla)$ satisfy $\nabla^gC=0$ and \eqref{eq:intro-curvature} with $(M,g)$
complete, and normalize $\kappa$ as in
Theorem~\ref{thm:intro-classification}.
\begin{enumerate}
\item The universal cover of $M$, with the lifted structure, is isomorphic
as a $(g,\nabla)$-structure to the complete simply connected Jordan model
$\widetilde M$ of the corresponding algebra.  Its underlying Riemannian
manifold is
\[
 \widetilde M\cong
 \begin{cases}
  \R^{\dim Z}\times\prod_{i=1}^k\Omega_{J_i}, & \kappa=0,\\
  \R^{k-1}\times\prod_{i=1}^k S_i, & \kappa=-1,\\
  S_-\times\R^k\times\prod_{i=1}^k S_i
   \;\cong\;S_-\times\prod_{i=1}^k\Omega_{J_i}, & \kappa=1.
 \end{cases}
\]
\item $M=\Gamma\backslash\widetilde M$ for a discrete group $\Gamma$ of
automorphisms of $(\widetilde M,g,\nabla)$ acting freely and properly
discontinuously.
\item Conversely, every model $\widetilde M$ has a compact quotient
$\Gamma\backslash\widetilde M$ by a discrete group $\Gamma$ of
transvections acting freely.
\end{enumerate}
Here $\Omega_{J_i}$ carries its scaled symmetric-cone metric, $S_i$ is
its determinant-one base with the induced metric, and all Euclidean
factors have their induced constant metrics.  The factor $S_-$ is a
round sphere of dimension $\dim E$ and radius $\sqrt{q_-}$ for
$\mathcal S^-(E)$ with $\dim E\ge2$, the real line if $\dim E=1$, a point
if $E=0$, and $\R^{\dim W+1}$ for $\mathcal P(W)$.
The cubic form and the connection on $\widetilde M$ are those obtained by
parallel extension from the local Jordan model.
\end{introthm}

Completeness here refers to $g$.  Compact examples include
$S^1\times\Sigma$ with $\Sigma$ a closed hyperbolic surface in the
negative branch (Example~\ref{ex:calabi-mixed}) and flat tori carrying
the parabolic structure of affine curvature $1$.  They do not appear in
the extrinsic classifications, which are local.

The products in Theorem~\ref{thm:intro-global} are Riemannian products
only; in particular the second form in the case $\kappa=1$ is an
isometry of metrics, not of cubic forms.  This is a basic feature of the
structure.  For nonzero affine curvature the manifold is often de
Rham reducible, but it is never $C$-reducible: no nontrivial parallel
orthogonal splitting splits the cubic form
(Proposition~\ref{prop:C-irreducible}).  The Calabi product is this
situation, and the Jordan algebra explains it: the factors are ideals of
the extension, but the section orthogonal to the total unit mixes their
radial directions (Section~\ref{subsec:metric-cubic-products} and
Example~\ref{ex:calabi-mixed}).

Finally, apolarity, the condition $\tr K_X=0$ for all $X\in TM$, is the
condition satisfied by Blaschke structures.  The apolar case is a special
case of Theorem~\ref{thm:intro-classification}, and in it the weights are
determined by the dimensions.

\begin{introcor}[Apolar classification]
\label{thm:intro-apolar-classification}
In Theorem~\ref{thm:intro-classification}, suppose that $C$ is nonzero and
trace-free.  Then $\kappa<0$.  After normalizing $\kappa=-1$, put
$d_i=\dim J_i$ and $D=\sum_i d_i$.  The factor weights and the section are
\begin{equation}\label{eq:intro-dim-weights}
              q_i=\frac{d_i}{D},\qquad
              \sum_i\sqrt{d_i}\,t_i=c.
\end{equation}
Conversely, every such section has parallel trace-free cubic form and
affine curvature $-1$.  Its cubic form is nonzero precisely when
$\sum_i\operatorname{rank}J_i\ge3$.
\end{introcor}

For nonzero affine curvature, every structure considered here is locally
realized as a centro-affine hypersurface (Section~\ref{sec:extrinsic}).
For Riemannian $g$ the list of local models in
Theorem~\ref{thm:intro-classification} therefore agrees with the
extrinsic classification of Cheng--Hu--Moruz \cite{ChengHuMoruz2017};
see also \cite{HuLiVrancken2011,Hildebrand2015}.  Hildebrand
\cite[Theorem~4.13]{Hildebrand2015} reduced the centro-affine problem to
unital Jordan algebras with nondegenerate trace form and classified the
semisimple case; he also constructed non-semisimple examples
\cite[\S5.6.1]{Hildebrand2015}, and graph immersions are treated in
\cite{Hildebrand2021}.  In particular, the list in
Theorem~\ref{thm:lorentz-jordan-factors} can also be read off from
\cite{ChengHuMoruz2017} through Section~\ref{sec:extrinsic}.  In this
paper, however, the extrinsic classifications are consequences, not
inputs.  The proofs of
Theorems~\ref{thm:intro-classification} and~\ref{thm:intro-global} and
of Corollary~\ref{thm:intro-apolar-classification} use no extrinsic
result.  Affine hypersurfaces with parallel cubic form have been studied
since Bokan--Nomizu--Simon \cite{Bokan-Nomizu-Simon1990}; in the locally
strongly convex case they were classified case by case, first in low
dimensions and then in general by Hu--Li--Vrancken
\cite{HuLiVrancken2011}, and the centro-affine counterpart was completed
by Cheng--Hu--Moruz \cite{ChengHuMoruz2017} (see
\cite{HuLiVrancken2011,ChengHuMoruz2017} for the earlier work).
Section~\ref{sec:extrinsic} recovers these classifications, including
the Calabi parameters, together with Hildebrand's description of locally
strongly convex hyperbolic proper affine hyperspheres
\cite{Hildebrand2015}, as consequences of
Theorem~\ref{thm:intro-classification}.  In particular, the iterated
Calabi products appearing there come from the ideal decomposition of the
extended Jordan algebra and its section orthogonal to the total unit.
Here $g$ is Riemannian; the indefinite case is not treated.

The paper is organized as follows.  Section~\ref{sec:preliminaries}
collects the facts on projective, statistical and Hessian structures.
Section~\ref{sec:intrinsic} shows that $(M,g)$ is locally symmetric with
invariant $K$, proves that the cubic form admits no parallel splitting,
and proves the trace lemma.  Section~\ref{sec:classification} constructs
the extension, classifies the Lorentzian factors and proves
Theorem~\ref{thm:intro-classification}.  Sections~\ref{sec:global}
and~\ref{sec:apolar} prove Theorem~\ref{thm:intro-global} and
Corollary~\ref{thm:intro-apolar-classification}, and
Section~\ref{sec:extrinsic} treats the extrinsic classifications.
Appendix~\ref{app:radial-trace} treats apolarity for an arbitrary radial
hyperplane, and Appendix~\ref{app:Shima} identifies the extension with
that of Mizuhara and Shima.

\section{Preliminaries}\label{sec:preliminaries}

We collect the facts on projective, statistical, and Hessian structures
that we need.

\subsection{Projective and statistical structures}

A torsion-free affine connection $\nabla$ is \emph{projectively flat} if,
locally, there are a flat torsion-free connection $D$ and a one-form
$\alpha$ such that
\begin{equation}\label{eq:projective-change}
       \nabla_XY=D_XY+\alpha(X)Y+\alpha(Y)X.
\end{equation}
Equivalently, its unparametrized geodesics are locally straight lines.
For a Ricci-symmetric connection in dimension at least three, projective
flatness is equivalent to
\begin{equation}\label{eq:projective-curvature}
 R^\nabla(X,Y)Z
 =\frac1{n-1}\{\operatorname{Ric}^\nabla(Y,Z)X
              -\operatorname{Ric}^\nabla(X,Z)Y\}
\end{equation}
together with the Codazzi equation for $\operatorname{Ric}^\nabla$; see
\cite[Chapter~II]{NomizuSasaki1994}.  For a Ricci-symmetric torsion-free
connection in dimension two, \eqref{eq:projective-curvature} carries no
information --- it is an algebraic identity --- and projective flatness is
equivalent to the Codazzi equation alone.

A pair $(g,\nabla)$ is a \emph{statistical structure} (also called a
dualistic structure) if $\nabla$ is torsion-free and $C:= \nabla g$ is
totally symmetric.  Its dual connection
$\nabla^*$ is defined by
\[
 Xg(Y,Z)=g(\nabla_XY,Z)+g(Y,\nabla^*_XZ).
\]
Defining $K$ by 
\begin{equation}\label{eq:intro-K}
g(K_XY,Z)=-\frac12C(X,Y,Z),
\end{equation}
one has
$\nabla^*=\nabla^g-K$, so $\nabla^gK=0$ implies
$R^\nabla=R^{\nabla^*}$, i.e. conjugate symmetry.  Combining this with
\eqref{eq:projective-curvature} is the key step in the proof of
Theorem~\ref{thm:constant-curvature}.

\subsection{Hessian structures and metrised Jordan algebras}

A \emph{Hessian structure} is a dualistic structure $(h,D)$ for which $D$
is flat.  Equivalently, in $D$-affine coordinates,
$h_{ij}=\partial_i\partial_j\Phi$ locally.  Put
$A=D-\nabla^h$.  Then
\begin{equation}\label{eq:Hessian-cubic}
 (D_Xh)(Y,Z)=-2h(A_XY,Z).
\end{equation}

A \emph{metrised Jordan algebra} is a real Jordan algebra $(J,\circ)$
with a nondegenerate associative symmetric bilinear form:
\[
       \langle x\circ y,z\rangle=\langle y,x\circ z\rangle.
\]
It is \emph{Euclidean} when the form is positive definite.  We use the
following local correspondence.

\begin{theorem}[Hessian--Jordan correspondence
{\cite[Theorem~3.9]{Hildebrand2014}}]
\label{thm:Hessian-Jordan}
If $(N,h,D)$ is Hessian, with $h$ any nondegenerate Hessian pseudo-metric,
and $\nabla^h(Dh)=0$, then
$x\circ y=A_xy$ with $A = D - \nabla^h$ defines a metrised Jordan algebra on every tangent space.
Conversely, a finite-dimensional metrised Jordan algebra determines a local
Hessian pseudo-metric with Levi--Civita parallel cubic form.  Parallel
transport identifies all tangent algebras locally.  More precisely, an
isometric isomorphism of the tangent metrised Jordan algebras at two base
points is the differential of a unique local Hessian isomorphism of germs.
\end{theorem}

\begin{proof}[Existence and local uniqueness]
The existence construction and the general local equivalence are
Hildebrand's \cite[Lemmas~3.5--3.7 and Theorem~3.9]{Hildebrand2014};
in particular, they allow indefinite metrics, nonunital algebras, and
nonsemisimple algebras.  The
uniqueness clause is what the present paper uses repeatedly, so we give a
short self-contained proof of it.

Since $D$ is flat and $A=D-\nabla^h$ is $\nabla^h$-parallel, the two
curvature tensors compare as
\begin{equation}\label{eq:Hessian-curvature-from-algebra}
                         R^h=-[A,A],
\end{equation}
that is, $R^h(x,y)=-[A_x,A_y]$.  In particular $R^h$ is $\nabla^h$-parallel,
so $(N,h)$ is locally symmetric.

Let $\phi:T_pN\to T_{p'}N'$ be an isometry of the tangent metrised Jordan
algebras, i.e. a linear isometry with $\phi(x\circ y)=\phi x\circ\phi y$.
Equivalently $\phi A_x\phi^{-1}=A'_{\phi x}$, so
\eqref{eq:Hessian-curvature-from-algebra} gives
$\phi\,R^h_p(x,y)\,\phi^{-1}=R^{h'}_{p'}(\phi x,\phi y)$.  By
Cartan's local theorem for locally symmetric spaces \cite[Chapter~XI]{KN96},
whose proof also works for pseudo-Riemannian metrics, $\phi$ is the differential at $p$ of a
local isometry $F$ of germs.  Both
$F_*A$ and $A'$ are $\nabla^{h'}$-parallel and agree at $p'$, hence agree on
a connected normal neighbourhood, so
\[
 F_*D=F_*(\nabla^h+A)=\nabla^{h'}+A'=D'
\]
and $F$ is a local Hessian isomorphism with differential $\phi$.  It is the
only one: a map preserving the flat connection $D$ is affine in $D$-affine
coordinates, hence determined by its value and differential at a single
point.
\end{proof}

For a simple Euclidean Jordan algebra $J$, the connected component of the
unit in the invertible set is its symmetric cone $\Omega_J$.  With the
canonical flat connection and the Hessian metric of
$-\log\det_J$, one has at the unit
\begin{equation}\label{eq:cone-normalization}
        A_xy=x\circ y,\qquad
        (Dh)(x,y,z)=-2h(x\circ y,z).
\end{equation}
The Koecher--Vinberg theorem identifies irreducible symmetric cones with
simple Euclidean Jordan algebras \cite[Chapter~III]{FarautKoranyi1994}.
This classical correspondence, and Shima's Jordan-algebraic treatment of
invariant projectively flat structures \cite{Shima1999}, preceded the general
local correspondence above.  We use Hildebrand's theorem in
its full nondegenerate form, particularly for the index-one factors.

For $\kappa<0$, the local Hessian model of the extension
\eqref{eq:intro-extension} is the standard cone model.
On a product of symmetric cones its potential has the form
$-\sum_i c_i\log\det_{J_i}$ with $c_i>0$, and the total unit is the
logarithmic radial field.  Orthogonality to it selects the corresponding
weighted determinant level.  On a single cone, normalizing the radial
coordinate gives the Riemannian splitting
\begin{equation}\label{eq:cone-splitting}
       (\Omega,h)\cong(\R,dt^2)\times(S,g_S),
       \qquad S=\{\det_J=1\},
\end{equation}
where $g_S$ is the induced metric.  The cubic form mixes the two factors;
see Section~\ref{subsec:metric-cubic-products}.
Hildebrand's homogeneous potentials and his centro-affine conic
construction describe the same local geometry
\cite[Theorems~5.3 and~5.8]{Hildebrand2014},
\cite[Theorems~4.13 and~4.14]{Hildebrand2015}.

The earlier characterizations of homogeneous self-dual cones by Tsuji
and Shima \cite{Tsuji1982,Shima1982} concern the symmetry and parallel
difference tensor of the canonical metric on an already given cone.
They provide context for the cone models.

\section{The intrinsic symmetric structure}
\label{sec:intrinsic}

We first show that $\nabla^gC=0$ and \eqref{eq:intro-curvature} make $(M,g)$ locally
symmetric with invariant $K$; this is what later allows us to pass from
germs to complete models.

We work on a connected manifold of dimension at least two, with
$\nabla$ torsion-free, $C=\nabla g$ totally symmetric, and
$K=\nabla-\nabla^g$.  Equation~\eqref{eq:intro-K} implies that $K_X$ is
self-adjoint and that
\begin{equation}\label{eq:parallel-equivalence}
                   \nabla^gC=0\quad\Longleftrightarrow\quad\nabla^gK=0.
\end{equation}
We write $R=R^g$ for the Levi--Civita curvature tensor.

We first record the constant-curvature characterization.

\begin{theorem}[Constant-curvature characterization
{\cite[Theorem~2.6]{KobayashiOhno2022}}]
\label{thm:constant-curvature}
Suppose $\dim M\ge2$ and $\nabla^gC=0$.  Then the following are equivalent:
\begin{enumerate}
\item $\nabla$ is projectively flat;
\item $\nabla$ has constant affine curvature, that is, there is a constant
$\kappa\in\R$ such that
\[
 R^\nabla(X,Y)Z
 =\kappa\{g(Y,Z)X-g(X,Z)Y\}.
\]
\end{enumerate}
\end{theorem}

\begin{proof}
This is the conjugate-symmetric specialization of the cited theorem.  We
recall the short argument, including the converse.  For a dualistic structure
one always has
\[
 g(R^\nabla(X,Y)Z,W)=-g(Z,R^{\nabla^*}(X,Y)W),
\]
while $\nabla^gK=0$ gives $R^\nabla=R^{\nabla^*}$, i.e. conjugate symmetry.
Hence $g(R^\nabla(X,Y)Z,W)$ is skew in $Z,W$, so $\operatorname{Ric}^\nabla$
is symmetric and \eqref{eq:projective-curvature} applies.  Writing
$\operatorname{Ric}^\nabla=(n-1)\gamma$, that equation reads
\[
 g(R^\nabla(X,Y)Z,W)=\gamma(Y,Z)g(X,W)-\gamma(X,Z)g(Y,W),
\]
and skew-symmetry in $Z,W$ forces $\gamma=\kappa g$ at each point, for a
function $\kappa$.  Finally the Codazzi equation
$(\nabla_X\gamma)(Y,Z)=(\nabla_Y\gamma)(X,Z)$ becomes
\[
 (X\kappa)g(Y,Z)+\kappa\,C(X,Y,Z)
 =(Y\kappa)g(X,Z)+\kappa\,C(Y,X,Z),
\]
and the total symmetry of $C$ cancels the cubic terms, leaving
\[
                (X\kappa)g(Y,Z)=(Y\kappa)g(X,Z).
\]
For $n\ge2$ this forces $d\kappa=0$.  See
\cite[Proposition~2.4 and Theorem~2.6]{KobayashiOhno2022} for the details,
including the two-dimensional case.

Conversely, suppose that the displayed constant-curvature identity holds.
Then
\[
                  \operatorname{Ric}^\nabla=(n-1)\kappa g,
\]
so \eqref{eq:projective-curvature} holds.  Moreover,
\[
  (\nabla_X\operatorname{Ric}^\nabla)(Y,Z)
       =(n-1)\kappa C(X,Y,Z)
\]
is totally symmetric, and hence $\operatorname{Ric}^\nabla$ satisfies the
Codazzi equation.  For $n\ge3$ these two conditions are equivalent to
projective flatness; for $n=2$ the Codazzi condition alone is equivalent to
projective flatness.
\end{proof}

For the rest of the paper, except where explicitly stated otherwise,
we impose the equivalent conditions of
Theorem~\ref{thm:constant-curvature} together with $\nabla^gC=0$.

\begin{remark}[Normalization by homothety]
\label{rem:homothety}
For a positive constant $a$, replace $g$ by $g'=ag$.  The Levi--Civita
connection and $K=\nabla-\nabla^g$ are unchanged, while
$C'=\nabla g'=aC$.  If \eqref{eq:intro-curvature} holds for $g$ with
constant $\kappa$, then it holds for $g'$ with constant $\kappa/a$.
When $\kappa\ne0$, taking $a=|\kappa|$ normalizes the affine
curvature to $\operatorname{sgn}\kappa$ without changing the underlying
connection or the parallel product $K$.
\end{remark}

\begin{proposition}[Local symmetry and invariance]
\label{prop:local-symmetry}
Under $\nabla^gC=0$ and \eqref{eq:intro-curvature}, the metric $g$ is locally symmetric.  Its local transvection pseudogroup preserves
$g$, $C$, $K$, and $\nabla$, and acts locally transitively.  A local
geodesic symmetry $s_p$ satisfies $s_p^*C=-C$.
\end{proposition}

\begin{proof}
Since $\nabla^gK=0$, comparison of the curvature tensors gives
\begin{equation}\label{eq:gauss}
 R(X,Y)Z
 =\kappa\{g(Y,Z)X-g(X,Z)Y\}-[K_X,K_Y]Z.
\end{equation}
Both terms on the right are Levi--Civita parallel, so $\nabla^gR=0$ and $g$ is locally
symmetric.

Since $(ds_p)_p=-\id$ and $C$ has odd degree, $(s_p^*C)_p=-C_p$; as
both tensors are parallel, $s_p^*C=-C$ on a connected normal neighborhood.  A composition of two
local geodesic symmetries preserves $C$.  Such compositions generate the
local transvection pseudogroup, which is locally transitive
\cite[Chapter~XI, \S1]{KN96}.  It preserves $g$ and $C$, hence $K$ by
\eqref{eq:intro-K}, and finally $\nabla=\nabla^g+K$.
\end{proof}

We record the homogeneous realization of a locally symmetric germ, which
also makes the comparison in Appendix~\ref{app:Shima} applicable.

\begin{remark}[Effective symmetric model of a germ]
\label{lem:global-symmetric-model}
Every pointed germ satisfying $\nabla^gC=0$ and \eqref{eq:intro-curvature} is
isomorphic to a germ in a complete
simply connected Riemannian symmetric space $(\widetilde M,\widetilde g)$
carrying a globally defined parallel tensor $\widetilde K$.  If $G$ is the
transvection group modulo the kernel of its action and $H$ is the stabilizer
of the base point, then $\widetilde M=G/H$ is effective and both
$\widetilde g$ and
$\widetilde\nabla=\nabla^{\widetilde g}+\widetilde K$ are $G$-invariant.
Moreover, $\widetilde\nabla$ has the same constant affine curvature
$\kappa$.
Indeed, by Proposition~\ref{prop:local-symmetry}, the pointed Riemannian germ is
locally symmetric.  The standard globalization of a locally symmetric germ
gives its complete simply connected symmetric model
\cite[Chapter~XI, \S2]{KN96}.  The tensor $K$ is parallel on the germ, so its
value at the base point is invariant under restricted holonomy.
For a locally symmetric metric, the restricted holonomy algebra is generated
by the curvature endomorphisms at the base point, so the local isometry of
germs identifies the restricted holonomy algebras of the germ and of its
complete symmetric model, and the transported value of $K$ is invariant
under the restricted holonomy of the model.  On the simply connected model
the full holonomy equals the restricted holonomy, and parallel transport
extends this value uniquely to a global parallel tensor $\widetilde K$.

The algebraic symmetries of $K$, the identity \eqref{eq:gauss}, and the
constant-curvature identity for $\nabla^{\widetilde g}+\widetilde K$ are
parallel tensor identities.  Since they hold at the base point, they hold
globally.  The transvection group acts transitively and preserves every
parallel tensor, in particular $\widetilde g$ and $\widetilde K$, and with them
$\widetilde\nabla$.  Dividing by the kernel of the
action makes the homogeneous presentation effective without changing the
space or the invariant tensors.
\end{remark}

For later use we record a small intrinsic consequence.  We say that
$(M,g,C)$ is $C$-reducible if there is a nontrivial local orthogonal
$\nabla^g$-parallel splitting $TM=E\oplus F$ such that
$C(E,F,TM)=0$.

\begin{proposition}[Cubic irreducibility]
\label{prop:C-irreducible}
If $\kappa\ne0$, then $(M,g,C)$ is not $C$-reducible.
\end{proposition}

\begin{proof}
Suppose $TM=E\oplus F$ were such a splitting.  By \eqref{eq:intro-K}
and the total symmetry of $C$, the condition $C(E,F,TM)=0$ gives
\[
 K_EF=0,\qquad K_EE\subset E,\qquad K_FF\subset F.
\]
Since the splitting is orthogonal and parallel, $g$ is locally a
Riemannian product, so $R(X,Y)X=0$ for $X\in E$ and $Y\in F$.  On the
other hand $K_YX=K_XY=0$ and $K_YK_XX\in K_FE=0$, so $[K_X,K_Y]X=0$.
For nonzero $X\in E$ and $Y\in F$, equation~\eqref{eq:gauss} becomes
\[
                  0=-\kappa\lVert X\rVert^2Y,
\]
a contradiction.
\end{proof}

\begin{remark}[$C$-irreducibility and de Rham reducibility]
\label{rem:C-vs-deRham}
Proposition~\ref{prop:C-irreducible} concerns splittings compatible with
$C$; the Riemannian manifold $(M,g)$ itself is often reducible.  In
the negative branch $M$ is locally isometric to $\R^{k-1}\times\prod_iS_i$ by
\eqref{eq:global-product}, hence de Rham reducible as soon as $k\ge2$.
The Calabi product is the situation in which de Rham factors are present
but coupled by the cubic form.  Both notions are local, so the distinction
persists on the universal cover.  See Example~\ref{ex:calabi-mixed} for an explicit case.
\end{remark}

For the algebraic classification and the apolar case we shall use the
following pointwise consequence of the same curvature identity.

\begin{lemma}[Algebraic trace obstruction]
\label{lem:algebraic-trace-obstruction}
Let $(V,h)$ be a finite-dimensional Euclidean vector space, and let
$K:V\times V\to V$ be a symmetric bilinear map such that
$h(K_xy,z)$ is totally symmetric.  For $\kappa\ge0$, put
\[
 R_\kappa(x,y)=\kappa\,x\wedge y-[K_x,K_y],\qquad
 (x\wedge y)z=h(y,z)x-h(x,z)y.
\]
Assume that each $R_\kappa(x,y)$ is a derivation of $K$, that is,
\[
 R_\kappa(x,y)(K_zw)
 =K_{R_\kappa(x,y)z}w+K_z(R_\kappa(x,y)w).
\]
If $\tr K_x=0$ for every $x\in V$, then $K=0$.
\end{lemma}

\begin{proof}
Suppose that $K\ne0$.  By polarization, the cubic polynomial
$\Phi(x)=h(K_xx,x)$ is not identically zero.  It is odd, so its maximum
on the unit sphere is a positive number $\lambda$.  At a maximizer $u$,
the first variation gives $K_uu=\lambda u$.  Since $K_u$ is self-adjoint,
it preserves $u^\perp$.

Let $v\in u^\perp$ be any unit eigenvector, with $K_uv=\mu v$.
The great circle $x(t)=\cos t\,u+\sin t\,v$ satisfies
\[
 \Phi(x(t))=\lambda\cos^3t+3\mu\cos t\,\sin^2t
                  +\Phi(v)\sin^3t.
\]
The second variation at $t=0$ gives
$-3\lambda+6\mu\le0$, that is, $\mu\le\lambda/2$.
On the other hand, direct evaluation gives
\[
 [K_u,K_v]u=(\mu^2-\lambda\mu)v,\qquad
 R_\kappa(u,v)u=(\lambda\mu-\mu^2-\kappa)v.
\]
Applying the derivation identity to $K_uu=\lambda u$ yields
\begin{equation}\label{eq:factorization}
 (\lambda\mu-\mu^2-\kappa)(\lambda-2\mu)=0.
\end{equation}
If the second factor vanishes, then $\mu=\lambda/2>0$.
Otherwise $\lambda-\mu\ge\lambda/2>0$ and
$\mu=\kappa/(\lambda-\mu)\ge0$.
So every eigenvalue of $K_u$ on $u^\perp$ is nonnegative, while its
eigenvalue on $\R u$ is $\lambda>0$, and $\tr K_u\ge\lambda>0$, contrary
to the hypothesis.
\end{proof}

\section{Jordan classification through the Hessian extension}
\label{sec:classification}

\subsection{The canonical extension}

We add one dimension in order to replace $\nabla$ by a flat connection.
For $\kappa>0$ the resulting metric is indefinite, and this is why
Lorentzian Jordan algebras appear in the positive branch.
The next proposition constructs the Hessian extension directly and
characterizes it by uniqueness.  Its existence part only requires
constant affine curvature; parallelism is what turns the extension into
the Jordan model used in the classification.

\begin{proposition}[Intrinsic Hessian extension and uniqueness]
\label{prop:signed-extension}
Let $g$ be a nondegenerate metric on a manifold of dimension at least two,
let $\nabla$ be torsion-free with $\nabla g$ totally symmetric, and suppose
that \eqref{eq:intro-curvature} holds with a constant $\kappa\ne0$.
On $\bar M=\R\times M$, put $e=\partial_t$ and
\begin{equation}\label{eq:extension-product}
\begin{aligned}
 &\bar g=-\frac1\kappa\,dt^2+g,\\
 &L_ee=e,\qquad L_eX=L_Xe=X,\\
 &L_XY=K_XY-\kappa g(X,Y)e\qquad(X,Y\in TM).
\end{aligned}
\end{equation}
Then $\bar D=\nabla^{\bar g}+L$ is flat and $(\bar g,\bar D)$ is Hessian.
Moreover,
\[
             \nabla^{\bar g}L=0
                    \quad\Longleftrightarrow\quad \nabla^gC=0.
\]
In the parallel case the tangent metrised Jordan algebra has unit $e$,
and its unit-orthogonal section recovers $(g,\nabla)$.

In this case, let $(\widehat M,\widehat g,\widehat L)$ be any local
codimension-one extension along $M$ such that
\begin{enumerate}
\item $\widehat g$ is nondegenerate, $\widehat g|_{TM}=g$, and
$TM=e^\perp$ along $M$ for a transverse field $e$ defined near $M$;
\item $\widehat L$ is symmetric, metrically associative and
$\nabla^{\widehat g}$-parallel, has unit $e$, and its tangential component
on $TM\times TM$ is $K$;
\item $\widehat D=\nabla^{\widehat g}+\widehat L$ is flat.
\end{enumerate}
Then $e$ is parallel, $\widehat g(e,e)=-1/\kappa$, and the extension is
locally isomorphic to \eqref{eq:extension-product} by an isomorphism
fixing $M$ and identifying the unit fields.  In particular, the product
metric and the normal length are determined by these conditions.
\end{proposition}

\begin{proof}
The product $L$ is symmetric.  For $X,Y,Z\in TM$,
$\bar g(L_XY,Z)=g(K_XY,Z)$ is totally symmetric, and
\[
                 \bar g(L_XY,e)=g(X,Y)=\bar g(Y,L_Xe).
\]
The remaining cases involving $e$ are immediate, so $L$ is metrically
associative.  It follows that $\bar D$ is torsion-free and
\[
                    (\bar D_u\bar g)(v,w)=-2\bar g(L_uv,w)
\]
is totally symmetric.

For vector fields on $M$ lifted independently of $t$, the connection is
\begin{equation}\label{eq:extension-connection}
\begin{aligned}
 \bar D_XY&=\nabla_XY-\kappa g(X,Y)e,\\
 \bar D_Xe&=\bar D_eX=X,\qquad \bar D_ee=e.
\end{aligned}
\end{equation}
Writing $(X\wedge Y)Z=g(Y,Z)X-g(X,Z)Y$, direct calculation gives
\[
\begin{split}
 R^{\bar D}(X,Y)Z
   ={}&R^\nabla(X,Y)Z-\kappa(X\wedge Y)Z\\
     &-\kappa\{(\nabla_Xg)(Y,Z)-(\nabla_Yg)(X,Z)\}e=0.
\end{split}
\]
All remaining curvature components vanish by
\eqref{eq:extension-connection}, and $(\bar g,\bar D)$ is Hessian.
Since the product splitting, $g$, and $e$ are parallel,
$\nabla^{\bar g}L=0$ is equivalent to $\nabla^gK=0$, and hence to
$\nabla^gC=0$.

In the parallel case, Theorem~\ref{thm:Hessian-Jordan} identifies $L$ with
the Jordan multiplication, with unit $e$.  We also have
\begin{equation}\label{eq:extension-commutator}
 [L_X,L_Y]Z=[K_X,K_Y]Z-\kappa(X\wedge Y)Z,\qquad
 [L_X,L_Y]e=0.
\end{equation}
Consequently $\bar R=-[L,L]$, consistently with flatness.  Projection of
\eqref{eq:extension-connection} to $e^\perp$ recovers $\nabla$.

For uniqueness, differentiate $\widehat L_e=\id$ with respect to
$\nabla^{\widehat g}$.  Parallelism of $\widehat L$ gives
$\widehat L_{\nabla^{\widehat g}_u e}=0$; evaluation on $e$ then yields
$\nabla^{\widehat g}e=0$.  In particular
$\sigma=\widehat g(e,e)$ is a nonzero constant.  The one-form
$\widehat g(e,\cdot)$ is then parallel, hence closed, so $e^\perp$ is
integrable with totally geodesic leaves.  The parallel field $e$ is
Killing, and its flow, starting from $M$, gives a local product with
metric $\sigma\,dt^2+g$.

Write $\widehat L_XY=K_XY+a(X,Y)e$.  Metric associativity gives
\[
 a(X,Y)\sigma
 =\widehat g(\widehat L_XY,e)
 =\widehat g(Y,\widehat L_Xe)=g(X,Y),
\]
so $a=\sigma^{-1}g$.  Flatness and the curvature formula on $M$ now imply
\[
 0=\widehat R(X,Y)Z+[\widehat L_X,\widehat L_Y]Z
             =(\kappa+\sigma^{-1})(X\wedge Y)Z.
\]
Since $\dim M\ge2$ and $g$ is nondegenerate, this forces
$\sigma=-1/\kappa$, and hence $a=-\kappa g$.  Parallel extension along
the unit flow determines the tensors near $M$, proving uniqueness.
\end{proof}

The equality $\widehat g|_{TM}=g$ fixes the homothety convention:
a constant rescaling is absorbed by the inverse rescaling of $\kappa$
as in Remark~\ref{rem:homothety}.
Locally, \eqref{eq:extension-product} is the same as the homogeneous
extension of Mizuhara and Shima \cite[Theorem~3]{MizuharaShima1999};
see Appendix~\ref{app:Shima}.  We do not use their construction.

\begin{proposition}[Functoriality of the extension]
\label{prop:extension-functoriality}
Assume $\kappa\ne0$ and identify the original manifolds with the zero
sections of their extensions.  Every local isomorphism
\[
 F:(M,g,\nabla)\longrightarrow(M',g',\nabla')
\]
lifts uniquely to a local Hessian isomorphism extending $F$ and sending
$e$ to $e'$.  Conversely, a local Hessian isomorphism of the extensions
maps unit-orthogonal leaves to unit-orthogonal leaves and restricts to a
local isomorphism of their induced structures.
\end{proposition}

\begin{proof}
Since $F$ preserves $g$ and $K=\nabla-\nabla^g$, the map
$\bar F(t,p)=(t,F(p))$ preserves \eqref{eq:extension-product}, and with it
$\bar g$ and $\bar D$.  Any lift agreeing with $F$ on the zero section
and carrying $e$ to $e'$ must intertwine the unit flows, which determines
it uniquely.

Conversely, a Hessian isomorphism preserves the difference tensor and
with it the unique Jordan unit.  It maps $e^\perp$ to $(e')^\perp$,
and preserves the induced metric and tangential product $K$, hence
$\nabla=\nabla^g+K$.  If necessary, translation along the unit flow
identifies the image leaf with the chosen zero section.
\end{proof}

\subsection{The Jordan factors}

We first record two elementary consequences of the Jordan identity.
Write $L_xy=x\circ y$.  Polarizing $[L_x,L_{x^2}]=0$ gives
\begin{equation}\label{eq:polarized-jordan-commutator}
 [L_x,L_{y\circ z}]+[L_y,L_{z\circ x}]+[L_z,L_{x\circ y}]=0.
\end{equation}
Denote the left-hand side applied to $w$ by $P(x,y,z;w)$.
Expanding $P(x,z,w;y)-P(y,z,w;x)=0$ and cancelling the products
of two quadratic terms gives, for $D=[L_x,L_y]$,
\begin{equation}\label{eq:inner-jordan-derivation}
 D(z\circ w)=(Dz)\circ w+z\circ(Dw),\qquad [D,L_z]=L_{Dz}.
\end{equation}

The ordinary trace form
\begin{equation}\label{eq:ordinary-trace-form}
                       \tau_0(x,y)=\tr L_{x\circ y}
\end{equation}
is symmetric and associative.  Indeed, with $D=[L_z,L_x]$,
\[
 \tau_0(x\circ y,z)-\tau_0(x,y\circ z)
       =\tr L_{Dy}=\tr[D,L_y]=0.
\]
It is also invariant under algebra automorphisms, since
$L_{\alpha x}=\alpha L_x\alpha^{-1}$.
We shall use these identities together with the following elementary
algebraic decomposition.

\begin{lemma}\label{lem:positive-decomposition}
Let $A$ be a finite-dimensional Jordan algebra with a positive-definite
associative inner product.  Then
\[
                  A=A_1\oplus\cdots\oplus A_k\oplus Z
\]
orthogonally, where the $A_i$ are simple Euclidean Jordan algebras and $Z$
has zero product.  If $A$ is unital, then $Z=0$.
\end{lemma}

\begin{proof}
If $I$ is an ideal, associativity shows that $I^\perp$ is an ideal.
Repeated orthogonal decomposition reduces $A$ to an orthogonal sum
of minimal ideals.  Let $A_0$ be one of them.  Since $A=A_0\oplus A_0^\perp$ with
both summands ideals,
\[
                A_0\circ A_0^\perp\subset A_0\cap A_0^\perp=0,
\]
so for an ideal $I$ of the algebra $A_0$ one has
$A\circ I=A_0\circ I+A_0^\perp\circ I\subset I$; that is, every ideal of $A_0$ is
an ideal of $A$.  Here the associative inner product is essential, since
in a general Jordan algebra an ideal of an ideal need not be an ideal.
Minimality of $A_0$
forces $A_0$ to be simple unless $A_0\circ A_0=0$.  In the simple case
$A_0$ has a unit \cite[Chapter~II]{Jacobson1968}, and the restricted inner
product is positive definite and associative, so $A_0$ is a simple
Euclidean Jordan algebra \cite[Chapter~III]{FarautKoranyi1994}.  The
zero-square ideals combine to $Z$.  Since $A_i\circ Z\subset A_i\cap Z=0$
and $Z\circ Z=0$, one has $A\circ Z=0$; hence if $A$ has a unit $e$, then
$z=e\circ z=0$ for every $z\in Z$.
\end{proof}

\subsubsection*{The index-one factors}
\label{subsec:positive-classification}

We next classify the indefinite factor required in
Theorem~\ref{thm:intro-classification}(3).  Throughout, a Lorentzian form
means a form of index one, including a negative form in dimension one.  A metrised Jordan algebra
$(J,B)$ is called $B$-irreducible if it has no nonzero proper nondegenerate
ideal.

For a Euclidean vector space $(E,(\,,\,)_E)$, let
\begin{equation}\label{eq:negative-spin-product}
 \mathcal S^-(E)=\R e\oplus E,
 \qquad
 (ae+x)\circ(be+y)
   =\bigl(ab-(x,y)_E\bigr)e+ay+bx .
\end{equation}
This is the spin factor associated with the negative-definite quadratic
form on $E$.  If $\dim E\ne1$, every associative Lorentzian form for which
$e$ is timelike is, up to notation,
\begin{equation}\label{eq:negative-spin-metric}
 B(e,e)=-q,\qquad B(e,E)=0,\qquad
 B(x,y)=q(x,y)_E,\qquad q>0.
\end{equation}
When $E=\R v$ and $(v,v)_E=1$, one additional parameter is possible:
\begin{equation}\label{eq:complex-spin-metric}
 B(e,e)=-q,\qquad B(e,v)=r,\qquad B(v,v)=q,
 \qquad q>0,\qquad r\in\R.
\end{equation}
These forms are determined in the proof of
Theorem~\ref{thm:lorentz-jordan-factors}.  The replacement
$v\mapsto-v$ changes $r$ to $-r$, so the isometry class
depends on $|r|$.  Notice that $\mathcal S^-(\R)$ is the real Jordan
algebra underlying $\mathbb C$.  We allow $E=0$, in which case
$\mathcal S^-(0)=\R e$ and its unit-orthogonal section is a point.

For a Euclidean vector space $(W,B_W)$, define the parabolic factor
\begin{equation}\label{eq:parabolic-space}
 \mathcal P(W)=\R e\oplus W\oplus\R u
\end{equation}
by declaring $e$ to be the unit and
\begin{equation}\label{eq:parabolic-product}
 u\circ u=0,\qquad u\circ w=0,\qquad w\circ z=B_W(w,z)u
 \qquad(w,z\in W).
\end{equation}
Put $N=W\oplus\R u$.  Then $N\circ N\subset\R u$ and $u\circ N=0$, so all
triple products of elements of $N$ vanish.  Since $e$ is the unit,
$\mathcal P(W)$ is commutative and associative, hence a Jordan algebra.
On $\mathcal P(W)$ we use the form
\begin{equation}\label{eq:parabolic-metric}
 \begin{aligned}
  &B(e,e)=-q,\qquad B(e,u)=1,\qquad B(u,u)=0,\\
  &B|_W=B_W,\qquad B(W,\R e\oplus\R u)=0,
 \end{aligned}
\end{equation}
where $q>0$.  This is no loss of generality.  Applying
$B(x\circ y,z)=B(y,x\circ z)$ to basis elements shows that a symmetric
bilinear form $B$ on $\mathcal P(W)$ is associative exactly when
\[
 B(u,u)=0,\qquad B(u,W)=0,\qquad B|_W=B(e,u)\,B_W,
\]
with $B(e,e)$ and $B(e,W)$ arbitrary.  If $B$ is nondegenerate, then
$\beta=B(e,u)\ne0$.  Replacing $u$ by $u/\beta$ replaces $B_W$ by
$\beta B_W$ in \eqref{eq:parabolic-product} and gives $B(e,u)=1$.  The
automorphism $w\mapsto w-B(e,w)u$, which fixes $e$ and $u$, then gives
$B(e,W)=0$.  The result is \eqref{eq:parabolic-metric} with
$q=-B(e,e)$.  Since $\operatorname{span}\{e,u\}$ is a hyperbolic plane,
this form is Lorentzian exactly when $B_W$ is positive definite, and $e$
is timelike exactly when $q>0$.

The case $W=0$ is also allowed.  The radical
$N=W\oplus\R u$ satisfies $N^3=0$; if $W\ne0$ then
$N^2=\R u$, whereas for $W=0$ it is square-zero.  We use
the term \emph{parabolic factor} rather than assign a fixed nilpotency step
to all dimensions.  When $\mathcal S^-(E)$ or $\mathcal P(W)$ occurs as a
factor of a larger algebra, as in
Theorem~\ref{thm:intro-classification}(3), its unit $e$ is written $e_-$.

\begin{theorem}[Lorentzian Jordan factors]
\label{thm:lorentz-jordan-factors}
Let $(J,\circ,B,e)$ be a finite-dimensional unital metrised Jordan algebra
over $\R$.  Assume that $B$ is Lorentzian and that $e$ is timelike.  Then
$J$ has an orthogonal decomposition into ideals
\begin{equation}\label{eq:lorentz-factor-decomposition}
             J=J_-\oplus J_1\oplus\cdots\oplus J_k,
\end{equation}
where the $J_i$ are simple Euclidean Jordan algebras and the unique
Lorentzian factor $J_-$ is one of the following:
\begin{enumerate}
 \item a negative spin factor $\mathcal S^-(E)$, including $E=0$, with metric
       \eqref{eq:negative-spin-metric} or, in dimension two,
       \eqref{eq:complex-spin-metric};
 \item a parabolic factor $\mathcal P(W)$ with metric
       \eqref{eq:parabolic-metric}.
\end{enumerate}
Conversely, every such orthogonal sum is a unital Lorentzian metrised
Jordan algebra with timelike unit precisely when
\begin{equation}\label{eq:timelike-total-unit}
             B(e_-,e_-)+\sum_{i=1}^kB(e_i,e_i)<0.
\end{equation}
The decomposition into $B$-irreducible ideals is unique up to permutation,
and the two alternatives for $J_-$ are mutually nonisomorphic.
\end{theorem}

\begin{proof}
If $I$ is an ideal, metric associativity shows that $I^\perp$ is an ideal
and $I\circ I^\perp=0$.  Splitting nondegenerate ideals repeatedly gives an
orthogonal sum of $B$-irreducible ideals.  Every summand is unital: the
component of $e$ in that summand is its unit.  Since $B$ has index one,
exactly one summand is Lorentzian and all remaining summands are positive
definite.  Lemma~\ref{lem:positive-decomposition} identifies the latter
with simple Euclidean Jordan algebras.  The unit of the Lorentzian
summand is timelike: its squared length is the squared length of the
total unit minus the positive squared lengths of the other units.

It remains to classify a $B$-irreducible Lorentzian summand, which we again
denote by $J$.  First suppose that $J$ is simple, and put
$d=\dim J$ and $q=-B(e,e)>0$.  Its centroid is
\[
 Z(J)=\{T\in\operatorname{End}_{\R}(J):TL_x=L_xT
                                      \text{ for all }x\in J\}.
\]
For $T\in Z(J)$, the unit gives $Tx=x\circ Te$, so $T$ is determined by
$Te$.  Moreover, its kernel and image are ideals, so every nonzero
centroid element is invertible.  For $S,T\in Z(J)$,
$STe=Te\circ Se=TSe$, and hence $ST=TS$.
So $Z(J)$ is a finite-dimensional commutative real division algebra,
and it is either $\R\,\mathrm{id}$ or isomorphic to $\mathbb C$: the
minimal polynomial of any element is irreducible over $\R$, hence linear
or quadratic, so a nonreal element gives $I\in Z(J)$ with
$I^2=-\mathrm{id}$.  Regarding $J$ as a complex vector space via $I$,
every $T\in Z(J)$ has a complex eigenvalue $a+bi$; then
$T-a\,\mathrm{id}-bI$ is not invertible, so it is zero.

Suppose first that $Z(J)=\R\,\mathrm{id}$.  Let $\tau_0$ be the
ordinary trace form \eqref{eq:ordinary-trace-form}, and define $T$ by
$\tau_0(x,y)=B(Tx,y)$.  Associativity of both forms gives
$TL_z=L_zT$, hence $\tau_0=cB$.  Evaluating at $(e,e)$ yields
\begin{equation}\label{eq:lorentz-ordinary-trace}
                         \tau_0=-\frac{d}{q}B.
\end{equation}
Put $V=e^\perp$ and $h=q^{-1}B|_V$, a positive-definite inner product.
Metric associativity gives, for $x,y\in V$,
\[
                   x\circ y=K_xy-h(x,y)e,
\]
where $K$ is symmetric and $h(K_xy,z)$ is totally symmetric.
Relative to $J=\R e\oplus V$, the scalar diagonal block of $L_x$ is
zero, so \eqref{eq:lorentz-ordinary-trace} gives
\[
                    \tr K_x=\tr L_x=\tau_0(x,e)=0.
\]
For $x,y\in V$, the derivation $D=[L_x,L_y]$ kills $e$ and is
$B$-skew-adjoint, since each $L_x$ is $B$-self-adjoint.
It preserves $V$, and its derivation identity restricts to that of $K$.  Expanding the product shows that
\[
                         D|_V=[K_x,K_y]-x\wedge y,
\]
where the wedge is formed with $h$.  Lemma~\ref{lem:algebraic-trace-obstruction},
applied with $\kappa=1$ and $R_1(x,y)=-D|_V$, gives $K=0$, so
\[
 (ae+x)\circ(be+y)=(ab-h(x,y))e+ay+bx,
 \qquad a,b\in\R,\quad x,y\in V,
\]
which identifies $J$ with $\mathcal S^-(E)$ for $E=V$ and
$(x,y)_E=h(x,y)$.

Suppose instead that $Z(J)\simeq\mathbb C$, and choose
$I\in Z(J)$ with $I^2=-\mathrm{id}$.  Put $v=Ie$.
The unit identity above gives $I=L_v$, so $I$ is $B$-self-adjoint and
\[
                         B(Ix,Iy)=-B(x,y).
\]
So the positive and negative indices of $B$ are equal, and since the
negative index is one, $\dim_{\R}J=2$.  The basis $e,v$ satisfies
$v^2=-e$, giving $J\simeq\mathbb C\simeq\mathcal S^-(E)$ for $E=\R v$ and
$(v,v)_E=1$.

It remains only to determine the metric on the spin factor.  Put
$\ell(x)=B(e,x)$ for $x\in E$.  Associativity gives
\[
 B(x,y)=B(x\circ y,e)=-B(e,e)(x,y)_E
\]
and, for $x,y,z\in E$,
\begin{equation}\label{eq:spin-cross-term}
             (x,y)_E\ell(z)=(y,z)_E\ell(x).
\end{equation}
If $\dim E\ne1$, equation~\eqref{eq:spin-cross-term} forces $\ell=0$,
giving \eqref{eq:negative-spin-metric}.  If $\dim E=1$, it imposes no
further restriction and gives \eqref{eq:complex-spin-metric}.  The
determinant of that form is $-q^2-r^2$, so it is Lorentzian.

Suppose next that $J$ is not simple.  Choose a nonzero proper ideal
$I\subset J$.  By $B$-irreducibility, $B|_I$ is degenerate, so
$I'=I\cap I^\perp$ is a nonzero ideal.  It is totally isotropic, and
index one gives $I'=\R b$ with $B(b,b)=0$.  Since $e$ is
timelike, $e^\perp$ is positive definite; hence $B(e,b)\ne0$.
Rescaling $b$, we may assume $B(e,b)=1$.

As $\R b$ is an ideal, write $x\circ b=\lambda(x)b$.
Metric associativity and the unit property give
\[
 \lambda(x)=B(x\circ b,e)=B(x,b\circ e)=B(x,b),
\]
that is,
\begin{equation}\label{eq:isotropic-ideal-product}
                x\circ b=B(x,b)b,\qquad b^2=0.
\end{equation}
The plane $\R e\oplus\R b$ is nondegenerate of index one, since its
Gram determinant is $-1$, so
\[
 J=\R e\oplus W\oplus\R b,\qquad
 W=(\R e\oplus\R b)^\perp,
\]
with $B_W=B|_W$ positive definite.  For $w,z\in W$, we have
$b\circ w=0$ and
$B(w\circ z,b)=B(w,z\circ b)=0$.  Since
$b^\perp=W\oplus\R b$, we can write
$w\circ z=w\mathbin{\cdot_W}z+\beta(w,z)b$.
Pairing with $e$ gives
$\beta(w,z)=B(w\circ z,e)=B_W(w,z)$, and
\begin{equation}\label{eq:isotropic-extension-product}
 w\circ z=w\mathbin{\cdot_W}z+B_W(w,z)b,\qquad
 b\circ W=0.
\end{equation}
The algebra $(W,\cdot_W)$ identifies with the quotient Jordan algebra
$b^\perp/\R b$, and $B_W$ is associative, as follows by pairing
\eqref{eq:isotropic-extension-product} with a third vector in $W$.

Apply Lemma~\ref{lem:positive-decomposition} to obtain an orthogonal
sum $W=S_0\oplus Z$, where $S_0$ is semisimple and $Z$ has zero product.
Suppose that $S_0\ne0$, let $f$ be its unit, and put
$\ell(s)=B_W(f,s)$ for $s\in S_0$.  Consider the graph
\begin{equation}\label{eq:graph-ideal}
                  I_0=\{s+\ell(s)b:s\in S_0\}.
\end{equation}
For $s,t\in S_0$, associativity gives
$\ell(s\mathbin{\cdot_W}t)=B_W(s,t)$, and thus
\[
 t\circ(s+\ell(s)b)
   =t\mathbin{\cdot_W}s+\ell(t\mathbin{\cdot_W}s)b\in I_0.
\]
Moreover, $Z\circ I_0=b\circ I_0=0$, while $e$ acts as the identity, so
$I_0$ is a nonzero proper ideal of $J$.  Its restricted metric
is $B_W|_{S_0}$ and is positive definite, contradicting
$B$-irreducibility.  It follows that $S_0=0$ and $W$ has zero product.

We have obtained
\[
 e\circ x=x,\qquad w\circ z=B_W(w,z)b,\qquad
 b\circ W=b^2=0.
\]
Together with $B(e,b)=1$, $B(b,b)=0$, and
$B(W,\R e\oplus\R b)=0$, these are
\eqref{eq:parabolic-space}--\eqref{eq:parabolic-metric}, with
$q=-B(e,e)>0$.  The parabolic factor is $B$-irreducible: its only
idempotents are $0$ and $e$, whereas a nontrivial orthogonal decomposition
into ideals would decompose the unit into two nonzero orthogonal
idempotents.  This completes the classification of the Lorentzian factor.

Conversely, the displayed products and metrics have all the required
properties.  In the semisimple case, uniqueness is the usual uniqueness of
the simple-ideal decomposition.  Otherwise the radical identifies the
parabolic factor.  The Euclidean factors form the largest semisimple ideal,
whose orthogonal complement is the parabolic factor.  This proves
uniqueness.  Finally, the spin factor is semisimple, whereas
$\mathcal P(W)$ has nonzero nilpotent radical
$N=W\oplus\R u$ with $N^3=0$; hence the two alternatives cannot be
isomorphic.
\end{proof}

\subsection{The classification and its local invariants}
\label{subsec:classification-proof}

The coordinates in \eqref{eq:intro-weighted-level} and
\eqref{eq:intro-positive-level} live on the Jordan model, not on the
extension $\R\times M$ of \eqref{eq:intro-extension}.  On the model the
unit $e_a$ of each factor is a parallel vector field of constant squared
length $\pm q_a$, so there is a coordinate $t_a$, unique up to an
additive constant, with $\partial_{t_a}=e_a/\sqrt{q_a}$ and level sets
orthogonal to $e_a$.  On a cone $\Omega_{J_i}$ it is the normalized
logarithmic radial coordinate.  The local isomorphism from the extension
to the model sends $e=\partial_t$ to the total unit, and comparing
$\bar g(e,\cdot)=-\kappa^{-1}dt$ on both sides gives, up to constants,
\[
 t=\sum_i\sqrt{q_i}\,t_i\quad(\kappa=-1),\qquad
 t=\sqrt{q_-}\,t_--\sum_i\sqrt{q_i}\,t_i\quad(\kappa=1).
\]
Thus \eqref{eq:intro-weighted-level} and \eqref{eq:intro-positive-level}
are the level sets of $t$ written in the factor coordinates of the model.

\begin{proof}[Proof of Theorem~\ref{thm:intro-classification}]
If $\kappa=0$, then $\nabla$ is flat and $(g,\nabla)$ is Hessian.
Theorem~\ref{thm:Hessian-Jordan} and
Lemma~\ref{lem:positive-decomposition} give the orthogonal decomposition
into simple Euclidean Jordan algebras and a zero-product algebra.
The corresponding Hessian germ is their product, by the existence and
uniqueness clauses of the correspondence.  This proves part~(1) and
its converse.

Suppose $\kappa<0$ and normalize $\kappa=-1$.
Proposition~\ref{prop:signed-extension} gives a positive-definite unital
Jordan extension, and Lemma~\ref{lem:positive-decomposition} gives
\begin{equation}\label{eq:EJA-decomposition}
                          \bar J=J_1\oplus\cdots\oplus J_k
\end{equation}
orthogonally, with simple Euclidean factors and no zero-product summand.
Their Hessian germs are the appropriately scaled symmetric-cone germs.
If $e_i$ is the unit of $J_i$, then $e=\sum_i e_i$ and
\[
                   q_i=\lVert e_i\rVert^2>0,\qquad \sum_iq_i=1.
\]
Each $e_i$ is parallel on the model, as in
Proposition~\ref{prop:signed-extension}.  With the factor coordinates
$t_i$ introduced above, so that
$E_i=e_i/\sqrt{q_i}=\partial_{t_i}$, the orthogonal leaves of $e$
are \eqref{eq:intro-weighted-level}.  On such a leaf,
\begin{equation}\label{eq:reverse-product}
                         X\circ Y=K_XY+g(X,Y)e.
\end{equation}
This identifies the model in part~(2).

For $\kappa>0$, normalize $\kappa=1$.  The extension is Lorentzian and
its total unit is timelike.  Theorem~\ref{thm:lorentz-jordan-factors}
gives exactly one negative spin or parabolic factor, together
with the simple Euclidean factors.  The unit normalization is
\begin{equation}\label{eq:positive-weight-normalization}
                         q_--\sum_{i=1}^k q_i=1,
\end{equation}
where $q_-=-B(e_-,e_-)$ and $q_i=B(e_i,e_i)$.
Since $E_-=e_-/\sqrt{q_-}$ has squared length $-1$ and
$E_i=e_i/\sqrt{q_i}$ has squared length $1$, the unit-orthogonal leaves
satisfy
\begin{equation}\label{eq:positive-unit-section}
                    -\sqrt{q_-}\,t_-+\sum_{i=1}^k\sqrt{q_i}\,t_i=c.
\end{equation}
This proves the stated form of part~(3), including its additional
two-dimensional spin parameter.

For the converse in either nonzero sign, take the local Hessian model
of any listed metrised Jordan algebra.  Its multiplication tensor $L$
is parallel, and its unit $e$ is parallel by differentiation of
$L_e=\id$, as in Proposition~\ref{prop:signed-extension},
and, as there, the leaves of $e^\perp$ are totally geodesic.
Put $\varepsilon=\kappa\in\{-1,1\}$, so that $B(e,e)=-\varepsilon$.
Metric associativity gives
\[
                         L_XY=K_XY-\varepsilon g(X,Y)e
                         \qquad(X,Y\in e^\perp),
\]
where $K$ is the tangential product.  It is parallel on the leaf.
Since $\bar R=-[L,L]$, expansion of the commutator yields
\[
                  R^g(X,Y)Z
                  =-[K_X,K_Y]Z+\varepsilon(X\wedge Y)Z.
\]
Consequently $\nabla=\nabla^g+K$ has affine curvature $\varepsilon$.
The cubic form is totally symmetric and parallel, and
Theorem~\ref{thm:constant-curvature} gives projective flatness.
Thus every listed model occurs.

Finally, Proposition~\ref{prop:extension-functoriality} and
Theorem~\ref{thm:Hessian-Jordan} identify local geometric isomorphisms
with isometric isomorphisms of the tangent algebras.
The orthogonal ideal decompositions are unique up to permutation.
On each simple Euclidean factor the associative metric has one positive
scale.  On a negative spin factor its form is
\eqref{eq:negative-spin-metric} or \eqref{eq:complex-spin-metric}; on a
parabolic factor it is \eqref{eq:parabolic-metric}.
Thus the listed weights and the invariant $|r|/q_-$ are complete.
\end{proof}

\begin{proposition}[The unit determines the section]
\label{prop:unit-rigidity}
In either nonzero branch, a local Hessian isomorphism from the extension
to a product of Jordan Hessian germs carries $e$ to the sum of the
factor units, and the original manifold to a
unit-orthogonal leaf.  In particular, in the negative branch the
original section is \eqref{eq:intro-weighted-level}, not an arbitrary
radial hyperplane.
\end{proposition}

\begin{proof}
A Hessian isomorphism preserves the metric, the flat connection, and
hence their difference tensor $L$; it intertwines the Jordan
multiplications and carries the unique unit to the unique unit.
The unit of a direct sum is the sum of its factor units.
The assertion about the section follows from $TM=e^\perp$.
\end{proof}

\begin{lemma}[The quadric in the positive branch]
\label{lem:positive-quadric}
Assume $\dim M\ge2$ and normalize $\kappa=1$.  Then $C=0$ if and
only if the signed extension is the single negative spin factor
\[
                    \mathcal S^-(\R^n)=\R e\oplus\R^n
\]
with its standard orthogonal associative metric and $B(e,e)=-1$.  In this
case $(M,g)$ has constant sectional curvature $1$ and is locally a round
sphere.  If it is complete and simply connected, it is the round sphere
$S^n$.
\end{lemma}

\begin{proof}
The identity \eqref{eq:intro-K} gives $C=0$ if and only if $K=0$.  In that
case the multiplication of the signed extension is
\[
 e\circ e=e,\qquad e\circ X=X,\qquad
 X\circ Y=-g(X,Y)e\quad(X,Y\in e^\perp),
\]
which is the negative spin product
\eqref{eq:negative-spin-product}.  Conversely, the tangential projection of
the product of this spin factor vanishes, so $K=C=0$.  Equation
\eqref{eq:gauss} then gives constant sectional curvature $1$.  The last
assertion is the standard complete simply connected space-form theorem.
\end{proof}

When $k=0$, so that $\bar J=J_-$ and $q_-=1$, the geometry of the section
can be read off directly.
For a negative spin factor of dimension at least three,
the tangential product vanishes and the section has sectional curvature
$1$.  The two-dimensional spin factor has vanishing cubic exactly
when $r=0$; its one-dimensional section is intrinsically flat.  For the
parabolic factor with $q=1$, put
$a=e+u$.  Then $a\in e^\perp$, $B(a,a)=1$, and, for $w,z\in W$,
\begin{equation}\label{eq:parabolic-tangential-product}
 K_aa=2a,\qquad K_aw=w,\qquad K_wz=B_W(w,z)a.
\end{equation}
Consequently $[K_x,K_y]=x\wedge y$, and the curvature identity gives
$R^g=0$.  This is the canonical nontrivial flat Riemannian model in the
positive affine-curvature branch.  Its explicit affine realization is
given in \eqref{eq:parabolic-exp-realization}; it identifies this tensor
with the exceptional Case~B model of Cheng--Hu--Moruz
\cite[Theorem~5.1 and Lemma~5.1]{ChengHuMoruz2017}.

\begin{remark}[The continuous moduli]
\label{rem:moduli}
The classification includes continuous parameters, which can be read off
without choosing coordinates.  Fix the unordered factor types.  In the flat
branch, local isomorphism preserving $g$ and $\nabla$ retains the $k$ positive
metric scales on the simple Euclidean factors.  Up to simultaneous homothety
of $(g,C)$, their relative scales instead form $\R_{>0}^k/\R_{>0}$, of
dimension $k-1$ when $k\ge1$; the dimension of the zero-product factor is
discrete and contributes no metric scale.  In the nonzero branches we use
the curvature normalization of Theorem~\ref{thm:intro-classification}.
In the negative branch the weights form the
open simplex
\[
             \{(q_1,\ldots,q_k):q_i>0,\ \sum_iq_i=1\},
\]
of dimension $k-1$.  In the positive branch the $k$ Euclidean weights are
arbitrary in $\R_{>0}^k$ and determine
$q_-=1+\sum_iq_i$, so this parameter space has dimension $k$.  The
two-dimensional negative spin factor contributes in addition the parameter
$|r|/q_-\in[0,\infty)$.  In every branch one finally divides by the finite
permutation group of mutually isomorphic factors.
\end{remark}

\section{Global structure and the cubic coupling}
\label{sec:global}

The local classification leaves two global questions: which complete
models occur, and how the cubic form behaves with
respect to their Riemannian product decompositions.

\subsection{Complete simply connected realizations}

We prove part~(1) of Theorem~\ref{thm:intro-global} by constructing the complete
simply connected Riemannian symmetric model in each branch and then
extending its parallel tensor $K$.

For $\kappa=0$, write the tangent algebra as
$A=Z\oplus\bigoplus_{i=1}^kJ_i$.  The global model is the Hessian product
\begin{equation}\label{eq:global-flat-product}
                    \Sigma_0=\R^{\dim Z}\times\prod_{i=1}^k\Omega_{J_i}.
\end{equation}
The first factor is Euclidean with zero cubic form; the cone factors
carry their scaled canonical Hessian metrics.  These metrics are
complete and their domains are simply connected.

For $\kappa=-1$, take the total-unit section
\begin{equation}\label{eq:global-model}
 \Sigma_-=
 \left\{(x_1,\ldots,x_k)\in\prod_{i=1}^k\Omega_{J_i}:
                     \sum_i\sqrt{q_i}\,t_i=c\right\},
 \qquad \sum_iq_i=1.
\end{equation}
Each cone has the Riemannian product splitting
\[
                   (\Omega_{J_i},h_i)\cong(\R,dt_i^2)\times(S_i,g_i),
\]
where $S_i$ is the determinant-one base with its induced metric.
Both the cone and its base are complete simply connected symmetric
spaces.  The equation in \eqref{eq:global-model} restricts only the
Euclidean radial variables, so
\begin{equation}\label{eq:global-product}
                   (\Sigma_-,g^{\Sigma_-})
                    \cong\R^{k-1}\times\prod_{i=1}^k(S_i,g_i)
\end{equation}
as Riemannian manifolds.  This section is complete and simply connected.
Its cubic form is the restriction of the ambient cubic and couples the
displayed factors (Section~\ref{subsec:metric-cubic-products}).
Under apolarity, \eqref{eq:forced-weights} gives $q_i=d_i/D$.

For $\kappa=1$, use \eqref{eq:lorentz-factor-decomposition} and put
$V_a=J_a\cap e_a^\perp$ for each factor, including $a=-$.
The tangent space of the section splits as
\begin{equation}\label{eq:positive-tangent-splitting}
 e^\perp=V_-\oplus\left(\bigoplus_{i=1}^kV_i\right)\oplus H,
 \qquad
 H=e^\perp\cap\operatorname{span}\{e_-,e_1,\ldots,e_k\}.
\end{equation}
These distributions are orthogonal and parallel, and $H$ is
positive definite of dimension $k$.  Each $V_i$ has the complete
simply connected model $S_i$.

For $J_-=\mathcal S^-(E)$ with $\dim E\ge2$, the product projected within
$J_-$ to $V_-$ vanishes.  Its metric has sectional curvature $1/q_-$,
and the complete simply connected model is
$S^{\dim E}(\sqrt{q_-})$.  In dimension one for $E$, the model is the
real line, including when $r\ne0$; for $E=0$ it is a point.
For $J_-=\mathcal P(W)$, the Jordan algebra is associative, so its
multiplication operators commute.  Hence $\bar R=-[L,L]=0$ on its
Hessian model, and its totally geodesic unit-orthogonal section is
flat.  Its complete simply connected model is $\R^{\dim W+1}$.
The underlying positive-branch metric is
\begin{equation}\label{eq:global-positive-product}
                   (\Sigma_+,g^{\Sigma_+})
                    \cong(S_-,g_-)\times\R^k
                              \times\prod_{i=1}^k(S_i,g_i).
\end{equation}
The local parallel tensor $K$ extends uniquely to this simply connected
symmetric space by the holonomy argument of
Remark~\ref{lem:global-symmetric-model}.

Let $\Sigma$ be the appropriate model.  A local isomorphism from a
neighborhood of $p\in M$ to one of $o\in\Sigma$ identifies $g_p$ and
$K_p$, and by \eqref{eq:gauss} also the curvature tensors.
If $(M,g)$ is complete and simply connected, the global
Cartan--Ambrose--Hicks theorem extends its differential to an isometry
\[
                              F:M\longrightarrow\Sigma
\]
of the complete simply connected symmetric spaces
\cite[Theorem~1.36]{CheegerEbin2008}.
The tensors $F_*K$ and $K^\Sigma$ are parallel and agree at $o$, so they
agree everywhere, and $F$ preserves $\nabla=\nabla^g+K$ as well as
$g$.  This proves part~(1) of Theorem~\ref{thm:intro-global}.

\subsection{Quotients and compact examples}
\label{subsec:compact-quotients}

Let $(M,g,\nabla)$ be complete.  Its universal cover with the lifted
structure is complete and simply connected, so part~(1) identifies it
with a model $\widetilde M$.  The deck transformations act on
$\widetilde M$ freely and properly discontinuously and preserve $g$ and
$\nabla$.  This proves part~(2).

For part~(3), let $G$ be the transvection group of the Riemannian
symmetric space $\widetilde M$.  A geodesic symmetry $s_p$ of
$\widetilde M$ satisfies $s_p^*K=-K$, since both tensors are parallel and
agree at $p$, as in Proposition~\ref{prop:local-symmetry}.  A transvection
is a product of two geodesic symmetries, so $G$ preserves $g$ and $K$,
and hence $\nabla$.  The model is the Riemannian product of a Euclidean
space, possibly a round sphere $S_-$, and the symmetric spaces $S_i$ of
noncompact type, and $G$ is the product of the transvection groups of the
factors.  Take a lattice of translations of the Euclidean factor, the
trivial group on the sphere, and on each $S_i$ a discrete group of
transvections acting freely with compact quotient, which exists by
Borel's theorem \cite{Borel1963}.  The product of these groups acts
freely on $\widetilde M$ with compact quotient.  This proves part~(3).

For instance, in Example~\ref{ex:calabi-mixed} the model is
$\R\times S_1$ with $S_1$ a hyperbolic plane, and a quotient is
$S^1\times\Sigma$ with $\Sigma$ a closed hyperbolic surface.  For the
parabolic factor the model is the flat space $\R^{\dim W+1}$, and $K$ has
constant components in a parallel orthonormal frame by
\eqref{eq:parabolic-tangential-product}, so every lattice of translations
gives a flat torus with parallel cubic form and affine curvature $1$.

\subsection{Metric products and mixed cubic terms}
\label{subsec:metric-cubic-products}

The distinction between the Riemannian product and the full structure
can be seen directly in the Jordan multiplication.
In either nonzero branch, write $\bar J=\bigoplus_aJ_a$ with factor
units $e_a$, and put
\[
                V_a=J_a\cap e_a^\perp,\qquad
                H=e^\perp\cap\operatorname{span}\{e_a\}.
\]
For $T=\sum_a\alpha_ae_a\in H$ and $X_a,Y_a\in V_a$, the ideal relations
give $L_TX_a=\alpha_aX_a$.  This vector is already tangent to $e^\perp$.
Consequently
\begin{equation}\label{eq:mixed-cubic-coupling}
                K_TX_a=\alpha_aX_a,\qquad
                C(T,X_a,Y_a)=-2\alpha_a\,g(X_a,Y_a).
\end{equation}
These mixed components between the radial factor and $S_a$ are nonzero
whenever $\alpha_a\ne0$ and $V_a\ne0$, although the two distributions are
orthogonal and parallel.  On the radial subspace itself,
\begin{equation}\label{eq:radial-cubic-coupling}
 C(T,S,U)=-2\sum_a B(e_a,e_a)\alpha_a\beta_a\gamma_a,
 \qquad T,S,U\in H,
\end{equation}
where $S=\sum_a\beta_ae_a$ and $U=\sum_a\gamma_ae_a$.

\begin{example}[A Calabi product that is de Rham reducible]
\label{ex:calabi-mixed}
Take $\kappa=-1$ and $\bar J=J_1\oplus J_2$, where $J_1=\R\oplus\R^2$ is
the spin factor of rank two and $J_2=\R$, with weights $q_1+q_2=1$.  The
base $S_1$ of $J_1$ is a hyperbolic plane and the base of $J_2$ is a
point, so \eqref{eq:global-product} gives
\[
                 (M,g)\cong\R\times S_1 .
\]
The unit radial tangent orthogonal to $e=e_1+e_2$ is
\[
              T=\sqrt{\frac{q_2}{q_1}}\,e_1
                 -\sqrt{\frac{q_1}{q_2}}\,e_2,
\]
and $TM=\R T\oplus TS_1$ is a parallel orthogonal splitting.  By
\eqref{eq:mixed-cubic-coupling} and \eqref{eq:radial-cubic-coupling},
\[
 C(T,X,X)=-2\sqrt{\frac{q_2}{q_1}}\,g(X,X)\quad(X\in TS_1),\qquad
 C(T,T,T)=\frac{2(q_1-q_2)}{\sqrt{q_1q_2}} .
\]
The first component is nonzero for $X\ne0$, so this de Rham splitting
does not split $C$, in accordance with Proposition~\ref{prop:C-irreducible}.
For the apolar weights $q_1=3/4$, $q_2=1/4$ of
Corollary~\ref{thm:intro-apolar-classification} one gets
$C(T,T,T)=4/\sqrt3$ and $C(T,X,X)=-(2/\sqrt3)\,g(X,X)$, so that
$\tr K_T=-\tfrac12\bigl(C(T,T,T)+\sum_{j=1}^2C(T,X_j,X_j)\bigr)=0$ for
an orthonormal basis $X_1,X_2$ of $TS_1$.  By Corollary~\ref{cor:HLV}
this is the Calabi product of the hyperboloid in $\R^3$ with a point: a
hyperbolic affine sphere in $\R^4$ whose Blaschke metric is the
Riemannian product $\R\times S_1$, while its cubic form couples the two
factors.
\end{example}

Proposition~\ref{prop:C-irreducible} gives the coordinate-free conclusion:
for $\kappa\ne0$, no nontrivial parallel orthogonal splitting makes
all mixed cubic components vanish.
For $\kappa=0$, the decomposition into Jordan ideals in
\eqref{eq:global-flat-product} is a product of Hessian
structures.  Even there, a further radial splitting of an individual
cone is generally only a metric splitting, as in
\eqref{eq:cone-splitting}.

\section{Apolarity and the distinguished section}
\label{sec:apolar}

Apolarity is the condition satisfied by the Blaschke structure of an
affine hypersurface, so this section prepares the comparison in
Section~\ref{sec:extrinsic}.  We now assume
\begin{equation}\label{eq:trace-free}
                         \tr_g K_X=0\qquad(X\in TM).
\end{equation}

\subsection{Exclusion of the flat and positive branches}

Both branches are excluded by the same intrinsic argument.

\begin{proposition}\label{prop:positive-exclusion}
If $\kappa\ge0$, $\nabla^gC=0$, and $C$ is trace-free, then $C=0$.
\end{proposition}

\begin{proof}
At any point $p$, take $V=T_pM$, $h=g_p$, and the symmetric product
$K_p$.  The cubic $h(K_xy,z)$ is totally symmetric by
\eqref{eq:intro-K}.  The Gauss identity~\eqref{eq:gauss} reads
\[
                       R^g(x,y)=\kappa\,x\wedge y-[K_x,K_y].
\]
Since $\nabla^gK=0$, each curvature endomorphism acts as a derivation
of $K$.  The trace-free condition~\eqref{eq:trace-free} and
Lemma~\ref{lem:algebraic-trace-obstruction} give $K_p=0$.
As $p$ was arbitrary, $K=0$ and hence $C=0$.
\end{proof}

In other words, $C\ne0$ and apolarity force $\kappa<0$.

\subsection{The dimension weights}

Normalize $\kappa=-1$ and retain the decomposition
\eqref{eq:EJA-decomposition}.  Put
\[
 d_i=\dim J_i,\qquad q_i=\lVert e_i\rVert^2,\qquad
 D=\sum_i d_i.
\]

\begin{lemma}\label{lem:Jordan-trace}
For $x_i\in J_i$,
\[
                 \tr_{J_i}L_{x_i}
                 =\frac{d_i}{q_i}\langle x_i,e_i\rangle.
\]
\end{lemma}

\begin{proof}
Write $J=J_i$ and $e=e_i$.  The ordinary trace form
$\tau_0(x,y)=\tr L_{x\circ y}$ of $J$ is symmetric and associative by
the argument following \eqref{eq:ordinary-trace-form}, and
$\tau_0(x,e)=\tr L_x$ because $x\circ e=x$.  Define
$T\in\operatorname{End}(J)$ by $\tau_0(x,y)=\langle Tx,y\rangle$.  Since
$\tau_0$ is symmetric, $T$ is self-adjoint for the positive-definite
inner product, so it is diagonalizable with real eigenvalues.  For
$x,y,z\in J$, associativity of both forms gives
\[
 \langle T(x\circ y),z\rangle=\tau_0(x\circ y,z)=\tau_0(y,x\circ z)
 =\langle Ty,x\circ z\rangle=\langle x\circ Ty,z\rangle ,
\]
so $TL_x=L_xT$.  Hence every eigenspace of $T$ is an ideal of $J$, and
$J$ is the direct sum of these ideals.  The factor $J$ is a simple Jordan
algebra by Lemma~\ref{lem:positive-decomposition}, so $T$ has only one
eigenvalue, and $T=c\,\mathrm{id}$.  Evaluation at $(e,e)$ gives
$d_i=\tr L_e=\tau_0(e,e)=c\,q_i$.  Thus $c=d_i/q_i$, and
$\tr L_x=\tau_0(x,e)=(d_i/q_i)\langle x,e\rangle$.
\end{proof}

Let $V=e^\perp=T_pM$.  By \eqref{eq:reverse-product},
$K_XY=P_V(X\circ Y)$ for $X,Y\in V$.  Since $L_Xe=X$ and $X\perp e$,
\begin{equation}\label{eq:restricted-trace}
                      \tr_VK_X=\tr_{\bar J}L_X.
\end{equation}
Write $X=\sum_iX_i$.  Lemma~\ref{lem:Jordan-trace} gives
\[
 \tr_VK_X
 =\sum_i\frac{d_i}{q_i}\langle X_i,e_i\rangle
 =\Bigl\langle X,\sum_i\frac{d_i}{q_i}\,e_i\Bigr\rangle,
\]
since the factors are orthogonal.  This vanishes on $e^\perp$
exactly when $\sum_i(d_i/q_i)e_i$ lies in $(e^\perp)^\perp=\R e$, that is,
\[
 \sum_i\frac{d_i}{q_i}\,e_i=\lambda e=\lambda\sum_ie_i
\]
for some $\lambda\in\R$.  The units $e_i$ lie in different summands, so
this means $d_i/q_i=\lambda$ for all $i$.  Then $q_i=d_i/\lambda$, and
$\sum_iq_i=1$ gives $\lambda=D$.  Hence
\begin{equation}\label{eq:forced-weights}
                         q_i=\frac{d_i}{D}.
\end{equation}
Substitution in the level equation of Theorem~\ref{thm:intro-classification}, followed by multiplication
by $\sqrt D$, gives
\begin{equation}\label{eq:distinguished-section}
                         \sum_i\sqrt{d_i}\,t_i=c.
\end{equation}

The converse follows from the same calculation.  Scale the associative
metric on each $J_i$ so that
$\lVert e_i\rVert^2=d_i/D$.  Then the total unit has length one, the section
\eqref{eq:distinguished-section} is its orthogonal section, and
\eqref{eq:restricted-trace} shows that its cubic is trace-free.  The reverse
curvature calculation in the proof of Theorem~\ref{thm:intro-classification} gives affine curvature
$-1$ and Levi--Civita parallel cubic form.

It remains only to distinguish quadrics from the nontrivial cases.

\begin{lemma}\label{lem:rank-criterion}
For the distinguished section, $C=0$ if and only if $\bar J$ has rank at
most two under the normalization \eqref{eq:forced-weights}.  Equivalently, for a positive-dimensional section,
\[
                 C\ne0\quad\Longleftrightarrow\quad
                 \sum_i\operatorname{rank}J_i\ge3.
\]
\end{lemma}

\begin{proof}
The cubic vanishes precisely when
$P_V(X\circ Y)=0$ for all $X,Y\in V=e^\perp$.  In that case
\[
                  X\circ Y=\langle X,Y\rangle e,
                  \qquad e\circ X=X,
\]
which is the rank-two spin-factor product when $V\ne0$, and the rank-one
algebra $\R$ when $V=0$.  Conversely, the unit complement in a rank-two
spin factor has product in $\R e$; the reducible rank-two algebra
$\R\oplus\R$ has the same property.  Rank is additive under direct sums.
\end{proof}

Proposition~\ref{prop:positive-exclusion}, equation
\eqref{eq:forced-weights}, and Lemma~\ref{lem:rank-criterion} complete the
proof of Corollary~\ref{thm:intro-apolar-classification}.

\section{Three extrinsic classifications as corollaries}
\label{sec:extrinsic}

We now identify the intrinsic models with their affine and centro-affine
realizations.  The three extrinsic classifications are thereby derived
from Theorem~\ref{thm:intro-classification} rather than used in its
proof.

\subsection{Affine and centro-affine hypersurfaces}

We recall the notions we need from \cite{NomizuSasaki1994}.  Let
$x:M^n\to\R^{n+1}$ be an immersion with a transversal vector field
$\xi$, and let $D$ be the flat connection of $\R^{n+1}$.  The Gauss and
Weingarten formulas
\[
 D_Xx_*Y=x_*(\nabla_XY)+h(X,Y)\xi,\qquad
 D_X\xi=-x_*(SX)+\tau(X)\xi
\]
define the induced torsion-free connection $\nabla$, the affine
fundamental form $h$, the shape operator $S$ and the transversal
connection form $\tau$.  The hypersurface is nondegenerate if $h$ is
nondegenerate and locally strongly convex if $h$ is definite; we then
choose $\xi$ so that $h$ is positive definite.  When $\tau=0$, the
Codazzi equation shows that $\nabla h$ is totally symmetric, so
$(h,\nabla)$ is a statistical structure.

The Blaschke normal is the transversal field with $\tau=0$ whose
volume form agrees with that of $h$.  The induced structure is then the
Blaschke structure, and its cubic form $C=\nabla h$ is apolar,
$\tr K_X=0$.  The hypersurface is an affine hypersphere if $S=\lambda\,\id$
for a constant $\lambda$; it is proper if $\lambda\ne0$, in which case
the affine normals meet at a center, and it is hyperbolic if
$\lambda<0$.  For an affine hypersphere the Gauss equation gives
$R^\nabla(X,Y)=\lambda\,(X\wedge Y)$, so its Blaschke structure has
constant affine curvature $\lambda$.

A centro-affine hypersurface is an immersion whose position vector $x$
is transversal, with $\xi=-\varepsilon x$ for a sign
$\varepsilon=\pm1$.  Then $\tau=0$ and $S=\varepsilon\,\id$, so the
induced structure $(h,\nabla)$ is a statistical structure of constant
affine curvature $\varepsilon$.  It need not be apolar.  A proper affine
hypersphere centered at the origin is a centro-affine hypersurface, and
its centro-affine structure agrees with its Blaschke structure up to a
constant scaling of $h$.

There is a direct local realization of every nonzero-branch model.
Since the unit of its Hessian extension satisfies $\bar D_Xe=X$,
flat-affine coordinates can be centered so that $e$ is the position
vector.  The inclusion $x$ of a unit-orthogonal leaf then satisfies
\[
                    \bar D_Xx_*Y
                    =x_*(\nabla_XY)-\kappa g(X,Y)x.
\]
This is a centro-affine immersion with the prescribed
intrinsic data.  In particular, the signed radial constructions below
realize the structures, rather than only their metric products.

\subsection{Radial realizations and Calabi parameters}

For reference, the simple Euclidean Jordan algebras and the bases of their
symmetric cones are listed below.  The rank-two matrix cases are
spin factors and are omitted.

\begin{table}[ht]
\centering
\small
\renewcommand{\arraystretch}{1.18}
\begin{tabular}{@{}lll@{}}
\toprule
Jordan algebra $J$ & restrictions & determinant-one base \\
\midrule
$\R$ & & point \\
$\R\oplus\R^m$ (spin factor) & $m\ge2$ &
$SO_0(1,m)/SO(m)$ \\
$\operatorname{Sym}(m,\R)$ & $m\ge3$ &
$SL(m,\R)/SO(m)$ \\
$\Herm(m,\mathbb C)$ & $m\ge3$ &
$SL(m,\mathbb C)/SU(m)$ \\
$\Herm(m,\mathbb H)$ & $m\ge3$ &
$SU^*(2m)/Sp(m)$ \\
$\Herm(3,\mathbb O)$ & & $E_{6(-26)}/F_4$ \\
\bottomrule
\end{tabular}
\caption{Simple Euclidean Jordan algebras and symmetric-cone bases.}
\label{tab:simple-EJA}
\end{table}

On a semisimple Euclidean Jordan algebra $J=\bigoplus_iJ_i$ with
symmetric cone $\Omega=\prod_i\Omega_{J_i}$ we use the function
\[
 \omega(x)=\lvert\det P_x\rvert^{1/2},\qquad P_x=2L_x^2-L_{x^2},
\]
where $P_x$ is the quadratic representation.  With $d_i=\dim J_i$ and
$r_i=\operatorname{rank}J_i$, one has
$\det P_x=(\det_{J_i}x)^{2d_i/r_i}$ on each simple factor
\cite[Proposition~III.4.2]{FarautKoranyi1994}, so
\begin{equation}\label{eq:omega-function}
                    \omega(x)=\prod_i\det_{J_i}(x_i)^{d_i/r_i}.
\end{equation}
We call the level sets of $\omega$ in $\Omega$ its $\omega$-level
surfaces.  Their role is to identify the apolar case: by
Proposition~\ref{prop:Calabi-coordinates}, a total-unit section is an
$\omega$-level surface exactly when the weights are the apolar weights
$q_i=d_i/D$ of Corollary~\ref{thm:intro-apolar-classification}.  These
are the hyperbolic affine hyperspheres of Corollary~\ref{cor:Hildebrand},
and the other weights give centro-affine hypersurfaces that are not
affine spheres.

\begin{proposition}[Radial levels and Calabi coordinates]
\label{prop:Calabi-coordinates}
Let $J=\bigoplus_{i=1}^kJ_i$ be semisimple Euclidean, and give its factors
metrics with $\lVert e_i\rVert^2=q_i>0$ and $\sum_iq_i=1$.
Let $\psi_i$ be the inclusion of the determinant-one base $S_i$ of
$\Omega_{J_i}$, and write a point of the product cone as
\[
                   x=\bigl(e^{s_1}\psi_1(p_1),\ldots,e^{s_k}\psi_k(p_k)\bigr),
                   \qquad p_i\in S_i.
\]
Then its total-unit section is
\begin{equation}\label{eq:weighted-logarithmic-level}
                         \sum_i q_i s_i=\mathrm{constant},
\end{equation}
and the unit radial coordinates satisfy $t_i=\sqrt{q_i}\,s_i$.
For two factors a unit-speed radial parametrization is
\begin{equation}\label{eq:weighted-two-factor-exponents}
                 s_1=\sqrt{\frac{q_2}{q_1}}\,\zeta,\qquad
                 s_2=-\sqrt{\frac{q_1}{q_2}}\,\zeta.
\end{equation}
After rescaling $\zeta$, this is the generalized Calabi
product $(e^\zeta\psi_1,e^{-\lambda\zeta}\psi_2)$ with $\lambda=q_1/q_2>0$.
In general, fix an ordering of the factors and set
\[
 Q_j=\sum_{i=1}^j q_i\qquad(1\le j\le k),
\]
so that $Q_k=1$.  At the $j$th binary step, $2\le j\le k$, the section
may be written
\begin{equation}\label{eq:negative-binary-Calabi}
       \Psi_j(\zeta,p,p_j)
       =\bigl(e^\zeta\Psi_{j-1}(p),e^{-\lambda_j\zeta}\psi_j(p_j)\bigr),
       \qquad
       \lambda_j=\frac{Q_{j-1}}{q_j}>0,
\end{equation}
where $\Psi_1=\psi_1$.  Conversely, an ordered $(k-1)$-tuple $\lambda_j>0$
determines the $q_i$ uniquely after the normalization $Q_k=1$, so the
$k-1$ weights in Remark~\ref{rem:moduli} correspond bijectively to the
$k-1$ Calabi parameters.

If $d_i=\dim J_i$, the $\omega$-level surfaces instead satisfy
\begin{equation}\label{eq:logarithmic-level}
                         \sum_i d_i s_i=\mathrm{constant}.
\end{equation}
They coincide with the total-unit sections precisely for the apolar
weights $q_i=d_i/D$, where $D=\sum_i d_i$.  In this case
\begin{equation}\label{eq:radial-coordinate-change}
                         t_i=\sqrt{\frac{d_i}{D}}\,s_i,
\end{equation}
and the two-factor exponents become
\begin{equation}\label{eq:two-factor-exponents}
                 s_1=\sqrt{\frac{d_2}{d_1}}\,\zeta,\qquad
                 s_2=-\sqrt{\frac{d_1}{d_2}}\,\zeta.
\end{equation}
\end{proposition}

\begin{proof}
The logarithmic radial field $\partial_{s_i}$ is $e_i$, so the radial
metric is $\sum_iq_i\,ds_i^2$.  Orthogonality to $\sum_ie_i$ gives
\eqref{eq:weighted-logarithmic-level}, and the length normalization gives
$t_i=\sqrt{q_i}\,s_i$.  Equation
\eqref{eq:weighted-two-factor-exponents} parametrizes the radial line
orthogonally to the total unit.  Rescaling $\zeta$ so that the first
exponent is $\zeta$ gives $\lambda=q_1/q_2$.  At the $j$th step, scaling the
first $j-1$ factors by $e^\zeta$ is the radial direction $\sum_{i<j}e_i$, whose squared
length is $Q_{j-1}$.  The vector $a\sum_{i<j}e_i+b\,e_j$ is orthogonal to
$\sum_{i\le j}e_i$ exactly when $aQ_{j-1}+bq_j=0$, which gives the
exponents $(\zeta,-\lambda_j\zeta)$ in \eqref{eq:negative-binary-Calabi}.
Conversely, $\lambda_j$ determines $Q_j=(1+\lambda_j^{-1})Q_{j-1}$, and
$Q_k=1$ then determines $Q_1=q_1$ and hence every $q_j$.

For the $\omega$-level statement, $\det_{J_i}(e^{s_i}\psi_i)=e^{r_is_i}$,
so \eqref{eq:omega-function} gives
$\log\omega(x)=\sum_id_is_i$.  This proves \eqref{eq:logarithmic-level}.
Comparison with \eqref{eq:weighted-logarithmic-level} gives
$q_i=d_i/D$, and the remaining formulas follow by substitution.
\end{proof}

Proposition~\ref{prop:signed-Calabi-coordinates} is the positive-branch
analogue of Proposition~\ref{prop:Calabi-coordinates}.  The radial
metric is now Lorentzian, the index-one factor is realized by its own
unit-orthogonal section rather than by a cone, and the Calabi parameters
become negative.  There is no analogue of the $\omega$-level statement,
since the positive branch is never apolar for $C\ne0$
(Proposition~\ref{prop:positive-exclusion}).

\begin{proposition}[Signed radial levels and Calabi parameters]
\label{prop:signed-Calabi-coordinates}
Let
\[
                  \bar J=J_-\oplus J_1\oplus\cdots\oplus J_k,
                  \qquad k\ge1,
\]
be a positive-branch algebra as in
Theorem~\ref{thm:intro-classification}(3).  Put
\[
 q_-=-B(e_-,e_-),\qquad q_i=B(e_i,e_i),
 \qquad q_--\sum_{i=1}^k q_i=1.
\]
Let $\psi_-$ and $\psi_i$ denote the local centro-affine realizations of
the unit-orthogonal sections of the corresponding factors; as in
Proposition~\ref{prop:Calabi-coordinates}, $\psi_i$ is the inclusion of
the determinant-one base $S_i$.  In flat-affine radial coordinates,
write a point as
\begin{equation}\label{eq:signed-radial-realization}
 \bigl(e^{s_-}\psi_-(p_-),\,\bigl(e^{s_i}\psi_i(p_i)\bigr)_{i=1}^{k}\bigr).
\end{equation}
Then the unit-orthogonal section of $\bar J$ is
\begin{equation}\label{eq:signed-logarithmic-level}
                 -q_-s_-+\sum_{i=1}^k q_is_i=c.
\end{equation}
Parametrizing this affine hyperplane by $\R^k$,
\eqref{eq:signed-radial-realization} becomes an iterated generalized
Calabi product.

More precisely, fix an ordering of the Euclidean factors and set
\[
 Q_0=q_-,\qquad Q_j=q_--\sum_{i=1}^j q_i
                    \quad(1\le j\le k).
\]
Then $Q_k=1$, and at the $j$th binary step the generalized Calabi product
may be written
\begin{equation}\label{eq:signed-binary-Calabi}
       \Psi_j(\zeta,p,p_j)
       =\bigl(e^\zeta\Psi_{j-1}(p),e^{-\lambda_j\zeta}\psi_j(p_j)\bigr),
       \qquad
       \lambda_j=-\frac{Q_{j-1}}{q_j}<-1.
\end{equation}
Here $\Psi_0=\psi_-$.  
Conversely, an ordered $k$-tuple $\lambda_j<-1$ determines the $q_i$ and
$q_-$ uniquely after the normalization $Q_k=1$.  Hence the $k$ metric
parameters in Remark~\ref{rem:moduli} correspond bijectively to the $k$ Calabi
parameters.

If $J_-=\mathcal S^-(\R)$ has metric
\eqref{eq:complex-spin-metric}, its additional invariant is internal to the
one-dimensional factor.  Identifying $\mathcal S^-(\R)$ with $\mathbb C$
by $e=1$, $v=\sqrt{-1}$, its unit-orthogonal section is the logarithmic
spiral
\begin{equation}\label{eq:spin-logarithmic-spiral}
       z(\theta)=e^{(r/q_-)\theta}
                 (\cos\theta+\sqrt{-1}\sin\theta).
\end{equation}
This spiral already appears in \cite[\S5.6]{Hildebrand2015}.
In the arctangent notation of Cheng--Hu--Moruz,
\[
 (x_2^2+x_3^2)^{\alpha_2}
 \exp\!\left(\alpha_3\arctan\frac{x_2}{x_3}\right),
\]
the correspondence is
\begin{equation}\label{eq:spin-CHM-parameter}
                    \frac{|r|}{q_-}
                    =\frac{|\alpha_3|}{2|\alpha_2|}.
\end{equation}

For the parabolic factor $\mathcal P(W)$, a factor realization in the
affine basis $(e_-,W,u)$ is
\begin{equation}\label{eq:parabolic-exp-realization}
 \psi_-(\rho,w)
       =e^\rho\left(e_-+w+
                 \left(q_-\rho+\frac12\lVert w\rVert_W^2\right)u\right).
\end{equation}
It also gives the single-factor model when $q_-=1$.
\end{proposition}

\begin{proof}
On every signed factor, the unit field satisfies
$\bar D_Xe=X$.  After choosing the affine origin it is the Euler
field, and its flow is ordinary dilation.  Starting from the section
orthogonal to the factor unit gives the radial form
$e^{s_a}\psi_a$.  Since the algebra decomposition is orthogonal, the
metric in the radial directions is
\[
                       -q_-\,ds_-^2
                       +\sum_{i=1}^k q_i\,ds_i^2.
\]
Orthogonality to the total unit is
\eqref{eq:signed-logarithmic-level}.

Suppose the first $j-1$ factors have already been combined.  Their total
unit has squared length $-Q_{j-1}$.  Combining this model with $J_j$ imposes
the binary radial equation
\[
                         -Q_{j-1}\zeta+q_js_j=0.
\]
Substitution of $s_j=-\lambda_j\zeta$ gives
\eqref{eq:signed-binary-Calabi}.  Since
$Q_{j-1}=1+\sum_{i=j}^k q_i>q_j$, one has $\lambda_j<-1$.
Conversely,
\[
 q_j=-\frac{Q_{j-1}}{\lambda_j},\qquad
 Q_j=Q_{j-1}\left(1+\frac1{\lambda_j}\right),
\]
and these equations can be solved backwards from $Q_k=1$.  This proves the
parameter correspondence.

For the two-dimensional spin factor, write $z=e^{\rho+\sqrt{-1}\theta}$.
In its standard flat-affine Hessian realization
$\bar g_z(X,Y)=B(z^{-2}X,Y)$, so
\[
                 \bar g=-q_-\,d\rho^2+2r\,d\rho\,d\theta
                            +q_-\,d\theta^2.
\]
The unit is $\partial_\rho$, and its orthogonal sections satisfy
$-q_-\,d\rho+r\,d\theta=0$.  This gives
\eqref{eq:spin-logarithmic-spiral}.  Choose $x_3=\operatorname{Re}z$ and
$x_2=\operatorname{Im}z$.  Along the spiral,
$x_2^2+x_3^2=e^{2(r/q_-)\theta}$ and
$\theta=\arctan(x_2/x_3)$ locally.  The displayed CHM factor is constant
exactly when $2\alpha_2r/q_-+\alpha_3=0$, proving
\eqref{eq:spin-CHM-parameter} up to reversal of orientation.

For $\mathcal P(W)$, use its commutative associative product.  In
logarithmic coordinates $\eta=\rho e_-+w+\sigma u$, the affine exponential is
\[
 \exp(\eta)=e^\rho
       \left(e_-+w+\left(\sigma+\frac12\lVert w\rVert_W^2\right)u\right).
\]
The Hessian metric $\bar g_x(X,Y)=B(x^{-2}\circ X,Y)$ pulls back to the
constant form
\[
                    -q_-\,d\rho^2+2\,d\rho\,d\sigma
                                  +B_W(dw,dw).
\]
The difference tensor in these logarithmic coordinates is the constant
algebra product, so this is the prescribed Hessian germ.
Its unit is $\partial_\rho$.  The unit-orthogonal section is
$\sigma=q_-\rho$, which proves \eqref{eq:parabolic-exp-realization}.
Its induced metric is $q_-\,d\rho^2+B_W(dw,dw)$.
Writing $m=\dim W$, the affine coordinates satisfy
\[
 x_{m+2}=\frac1{2x_1}\sum_{\nu=2}^{m+1}x_\nu^2
                           +q_-x_1\log x_1.
\]
A linear rescaling removes $q_-$ from this factor realization.
For $q_-=1$ this is \eqref{eq:CHM-exceptional-model}.
\end{proof}

\subsection{The Hu--Li--Vrancken classification}

\begin{corollary}[Hu--Li--Vrancken \cite{HuLiVrancken2011}]
\label{cor:HLV}
Let $x:M^n\to\R^{n+1}\, (n \geq 2)$ be a locally strongly convex affine hypersurface
whose cubic form is Levi--Civita parallel.  Then $x(M)$ is locally affinely
equivalent to a quadric, to one of the standard embeddings of
\[
 \frac{SL(m,\R)}{SO(m)},\quad
 \frac{SL(m,\mathbb C)}{SU(m)},\quad
 \frac{SU^*(2m)}{Sp(m)},\quad
 \frac{E_{6(-26)}}{F_4},
\]
or to an iterated Calabi product of these standard embeddings, hyperboloids,
and points.  In the three matrix families, $m\ge3$.
\end{corollary}

\begin{proof}
The Blaschke data satisfy $C=\nabla g$ and the apolarity condition.
Bokan--\allowbreak Nomizu--\allowbreak Simon show that parallel cubic form forces the hypersurface
to be an affine hypersphere \cite{Bokan-Nomizu-Simon1990}.  If $C=0$, the
Pick--Berwald theorem gives a quadric.  Otherwise the affine-sphere
curvature identity puts its Blaschke data in
Corollary~\ref{thm:intro-apolar-classification}, which forces the affine
curvature to be negative.

The classification of simple Euclidean Jordan algebras
\cite[Chapter~V]{FarautKoranyi1994} gives the displayed irreducible
spaces, with the rank-two spin factor giving the hyperboloid.  Orthogonal
direct sums of the algebras give products of symmetric cones, and the
distinguished section \eqref{eq:distinguished-section} is the iterated
Calabi product.  More explicitly, for two factors of dimensions
$d_i=n_i+1$, formula \eqref{eq:two-factor-exponents} gives
\[
 \left(c_1e^{\sqrt{(n_2+1)/(n_1+1)}\,u}\psi_1,
       c_2e^{-\sqrt{(n_1+1)/(n_2+1)}\,u}\psi_2\right),
\]
which is the usual Calabi-product parametrization.  Iteration gives the
general case and the asserted list.
\end{proof}

\subsection{The positive-definite Hildebrand description}

Let $J=\bigoplus_iJ_i$ be semisimple Euclidean, let $\Omega$ be its
symmetric cone, and let $\omega$ be the function
\eqref{eq:omega-function}.  In logarithmic radial variables its level
sets are \eqref{eq:logarithmic-level}.
\begin{corollary}[Hyperbolic proper affine hyperspheres
\cite{Hildebrand2015}]
\label{cor:Hildebrand}
\leavevmode\par\noindent
Every locally strongly convex hyperbolic proper affine hypersphere
with Levi--Civita parallel cubic form is locally affinely equivalent
to a level surface of the $\omega$-function of a semisimple Euclidean
Jordan algebra.  Conversely, every such level surface is a locally
strongly convex hyperbolic proper affine hypersphere with parallel
cubic form.  Direct sums of Jordan algebras correspond to Calabi
products.
\end{corollary}

\begin{proof}
If \(C\neq0\), this follows from Corollary~\ref{thm:intro-apolar-classification} and
Proposition~\ref{prop:Calabi-coordinates}.
If \(C=0\), the Pick--Berwald theorem gives a hyperbolic quadric,
which is the \(\omega\)-level associated with a rank-two spin factor.
The converse follows from Corollary~\ref{thm:intro-apolar-classification} in rank at least three and
directly from the spin-factor model in rank at most two.
\end{proof}

\subsection{The Cheng--Hu--Moruz classification}

\begin{corollary}[Cheng--Hu--Moruz \cite{ChengHuMoruz2017}]
\label{cor:CHM}
Let $x:M^n\to\R^{n+1}$, $n\ge2$, be a locally strongly convex
centro-affine hypersurface whose cubic form is Levi--Civita parallel.  Then,
locally and up to centro-affine equivalence, it is one of the following:
\begin{enumerate}
\item a locally strongly convex nondegenerate hyperquadric centered at the origin;
\item an iterated generalized Calabi product, with point factors allowed;
\item one of the four non-spin standard symmetric embeddings in
Table~\ref{tab:simple-EJA};
\item the exceptional flat model
\begin{equation}\label{eq:CHM-exceptional-model}
 x_{n+1}=\frac1{2x_1}\sum_{\nu=2}^n x_\nu^2+x_1\log x_1.
\end{equation}
\end{enumerate}
In item~(2), the positive-dimensional irreducible factors are those in
items~(1), (3), and~(4), together with the one-dimensional logarithmic
spirals
\begin{equation}\label{eq:CHM-spiral-factor}
                  \theta\longmapsto
                  e^{a\theta}(\cos\theta,\sin\theta),
                  \qquad a\ge0,
\end{equation}
where $a=0$ is the one-dimensional quadric.  The factor combinations and
parameters in item~(2) are restricted as follows.  In the negative branch,
all factors arise from simple Euclidean Jordan algebras, with point factors
allowed, and each binary Calabi parameter satisfies $\lambda>0$.  In the
positive branch, exactly one factor arises from a negative spin or parabolic
algebra; all remaining factors arise from simple Euclidean Jordan algebras.
After placing the negative spin or parabolic factor first and adjoining the
Euclidean factors successively, each binary parameter satisfies
$\lambda_j<-1$, as in \eqref{eq:signed-binary-Calabi}.  These restrictions
ensure that the induced centro-affine metric is positive definite.
Conversely, every model in this list, subject to these restrictions, is
locally strongly convex and has Levi--Civita parallel cubic form.
\end{corollary}

\begin{proof}
Choose the centro-affine normalization $-\varepsilon x$ so that the induced
metric $g$ is positive definite.  The centro-affine Gauss equation gives
\[
 R^\nabla(X,Y)Z
   =\varepsilon\{g(Y,Z)X-g(X,Z)Y\},\qquad \varepsilon\in\{-1,1\}.
\]
Thus the intrinsic data satisfy Theorem~\ref{thm:intro-classification} with $\kappa=\varepsilon$.

For $\kappa=-1$, the simple Euclidean Jordan factors give the standard
symmetric embeddings in Table~\ref{tab:simple-EJA}; the rank-two spin factor
is a hyperquadric.  Orthogonal direct sums give generalized Calabi products
with $\lambda>0$, by the logarithmic radial calculation of
Proposition~\ref{prop:Calabi-coordinates}.  For $\kappa=1$, a negative spin
factor of dimension at least three gives a hyperquadric by
Lemma~\ref{lem:positive-quadric}; the same holds in dimension two when
$r=0$.  When $r\ne0$, the factor is \eqref{eq:CHM-spiral-factor}, and
\eqref{eq:spin-CHM-parameter} identifies its invariant with the angular
parameter in the arctangent family of
\cite[Theorem~6.1(iii)]{ChengHuMoruz2017}.  The parabolic factor gives
\eqref{eq:CHM-exceptional-model} by
\eqref{eq:parabolic-exp-realization};
$W=0$ gives its one-dimensional member.  When Euclidean ideals are present,
Proposition~\ref{prop:signed-Calabi-coordinates} realizes the signed radial
section as an iterated generalized Calabi product.  Formula
\eqref{eq:signed-binary-Calabi} gives a bijection between its $k$ intrinsic
weights and the $k$ Calabi parameters $\lambda_j<-1$, while
\eqref{eq:spin-CHM-parameter} accounts for the additional invariant of the
two-dimensional spin factor.  The fundamental theorem
of centro-affine hypersurfaces identifies isomorphic metric and cubic data up
to a centro-affine transformation.  This proves the list with the stated
factor and parameter restrictions.  Conversely, the permitted negative-branch
products have positive-definite Jordan extensions, and the permitted
positive-branch products have index-one extensions with timelike total unit,
so their unit-orthogonal sections are positive definite; the reverse
constructions in Theorem~\ref{thm:intro-classification} give the parallel
cubic form and prove the converse.
\end{proof}

In Corollaries~\ref{cor:HLV}, \ref{cor:Hildebrand}, and \ref{cor:CHM}
the list of models is the list of Jordan factors, and the Calabi product
is the direct sum of Jordan algebras.  The immersion is used only in this
last step, to compare the intrinsic models with the classical lists.

\appendix

\section{Trace of a radial level section}
\label{app:radial-trace}

We record the trace calculation for an arbitrary radial hyperplane.  It
shows directly why the radial direction defined by the unit $e$ of the
signed extension is special.

Let $\bar J=J_1\oplus\cdots\oplus J_k$ be a product of simple Euclidean
Jordan algebras.  Let $e_i$ be the unit of $J_i$ and put
\[
 q_i=\langle e_i,e_i\rangle,
 \qquad E_i=\frac{e_i}{\sqrt{q_i}},
 \qquad d_i=\dim J_i.
\]
Here $E_i$ is a unit radial vector, whereas
$L_{E_i}=q_i^{-1/2}\id_{J_i}$.

Consider a radial level hypersurface with unit normal
\[
              \nu=\frac1A\sum_{i=1}^k a_iE_i,
              \qquad A^2=\sum_{i=1}^k a_i^2.
\]
For $X=\sum_iX_i$ tangent to the hypersurface, set
$x_i=\langle X_i,E_i\rangle$.  The tangency condition is
\par\smallskip
\begin{equation}\label{eq:appendix-tangency}
                         \sum_i a_ix_i=0.
\end{equation}
Lemma~\ref{lem:Jordan-trace} gives
\begin{equation}\label{eq:appendix-ambient-trace}
                  \tr_{\bar J}L_X
                  =\sum_i\frac{d_i}{\sqrt{q_i}}x_i.
\end{equation}
If $K^\Sigma_XY=P_{\nu^\perp}(X\circ Y)$ is the tensor of the restricted
cubic, then
\begin{align}
 \tr_{T\Sigma}K^\Sigma_X
 &=\tr_{\bar J}L_X-\langle L_X\nu,\nu\rangle \notag\\
 &=\sum_i\frac1{\sqrt{q_i}}
       \left(d_i-\frac{a_i^2}{A^2}\right)x_i.
 \label{eq:appendix-section-trace}
\end{align}
Consequently the restricted cubic is trace-free exactly when there exists a
constant $\rho$ such that
\begin{equation}\label{eq:appendix-general-condition}
 \frac1{\sqrt{q_i}}
 \left(d_i-\frac{a_i^2}{A^2}\right)=\rho a_i
 \qquad(i=1,\ldots,k).
\end{equation}

For the section arising from the signed extension, Proposition
\ref{prop:unit-rigidity} gives $\nu=e=\sum_i e_i$.  With
$\lVert e\rVert=1$, this means $a_i=\sqrt{q_i}$ and $A=1$.  On the tangent
hyperplane \eqref{eq:appendix-tangency}, the last term in
\eqref{eq:appendix-section-trace} then cancels, since
\[
 \sum_i\frac{a_i^2}{A^2}\frac{x_i}{\sqrt{q_i}}
 =\sum_i\sqrt{q_i}\,x_i=\sum_ia_ix_i=0,
\]
and \eqref{eq:appendix-general-condition} reduces to
\[
                         \frac{d_i}{q_i}=\text{constant},
\]
and with $\sum_iq_i=1$ this gives $q_i=d_i/\sum_jd_j$, recovering \eqref{eq:forced-weights}.

For a general radial hyperplane, apolarity is instead given by
\eqref{eq:appendix-general-condition}, and this determines the section
uniquely.

\begin{proposition}[Uniqueness of the apolar radial section]
\label{prop:radial-apolarity}
Let $\bar J=\bigoplus_iJ_i$ be as above, with the associative metrics scaled
so that $\lVert e_i\rVert^2=q_i$ and $\sum_iq_i=1$.  Among all radial
hyperplane directions, there is exactly one, up to reversal of the unit
normal, whose induced cubic form is trace-free.  This is the total-unit
direction $\nu=e$ if and only if $q_i=d_i/D$, and in that case the
corresponding level sections are given by
\eqref{eq:distinguished-section}, up to homothety.
\end{proposition}

\begin{proof}
Put $b_i=a_i/A$, so that $\sum_ib_i^2=1$, and set
$\rho'=\rho A$.  Condition \eqref{eq:appendix-general-condition} becomes
\begin{equation}\label{eq:appendix-quadratic}
                b_i^2+\rho'\sqrt{q_i}\,b_i-d_i=0
                \qquad(i=1,\ldots,k).
\end{equation}
For fixed $\rho'$, the two roots in the $i$th equation have opposite
signs.  If $\rho'>0$, its negative root has absolute value strictly larger
than $\sqrt{d_i}\geq1$ (use
$b_i^2=d_i-\rho'\sqrt{q_i}\,b_i$), which is impossible because
$\sum_i b_i^2=1$; so every $b_i$ is positive.  If $\rho'<0$, the same
argument applied to the positive root shows that every $b_i$ is negative;
reversing $\nu$ reduces this to the preceding case.  If $\rho'=0$, then
$|b_i|=\sqrt{d_i}$ for every $i$, so $\sum_i b_i^2=D$; this is impossible
unless $D=1$, which is the trivial one-dimensional case and is unique up to
orientation.  Hence, after reversing the normal if necessary, all $b_i$
are positive.

For positive $b_i$, equation \eqref{eq:appendix-quadratic} determines
$b_i$ from $\rho'$ as the positive root
\[
 b_i(\rho')
 =\frac{-\rho'\sqrt{q_i}+\sqrt{\rho'^2q_i+4d_i}}{2}
 =\frac{2d_i}{\rho'\sqrt{q_i}+\sqrt{\rho'^2q_i+4d_i}},
\]
which is a strictly decreasing function of $\rho'\in\R$, tending to
$+\infty$ as $\rho'\to-\infty$ and to $0$ as $\rho'\to+\infty$.  Hence
$\rho'\mapsto\sum_ib_i(\rho')^2$ is a continuous strictly decreasing
bijection onto $(0,\infty)$, and there is a unique $\rho'$ with
$\sum_ib_i(\rho')^2=1$.  This proves existence and uniqueness.

For $\nu=e$ one has $b_i=\sqrt{q_i}$, and \eqref{eq:appendix-quadratic}
reads $q_i(1+\rho')=d_i$; summing over $i$ gives $\rho'=D-1$ and
$q_i=d_i/D$.  Conversely, if $q_i=d_i/D$ then $b_i=\sqrt{q_i}$ solves
\eqref{eq:appendix-quadratic} with $\rho'=D-1$, so by uniqueness it is the
apolar section, and multiplying $\sum_i\sqrt{q_i}\,t_i=c$ by $\sqrt D$ gives
\eqref{eq:distinguished-section}.
\end{proof}

Corollary~\ref{thm:intro-apolar-classification} determines the weights
from the intrinsic structure.  Proposition~\ref{prop:radial-apolarity}
instead fixes the ambient factor metrics and finds the unique apolar
radial hyperplane; when $q_i=d_i/D$, it is the total-unit section of
Corollary~\ref{thm:intro-apolar-classification}.

\section{The Mizuhara--Shima extension}
\label{app:Shima}

We identify \eqref{eq:intro-extension} with the earlier homogeneous
construction of Mizuhara and Shima, including its sign convention.
Nothing in the paper depends on this appendix.
Let $G/H$ be effective, let $o=\{H\}$, and put
$V=T_o(G/H)$.  For an invariant connection, define
\[
 q(X)=X_o^*,\qquad f(X)v=-(\nabla_vX^*)_o,
\]
where $X^*$ is induced by $\exp(-tX)$.  Torsion-freeness and the curvature
identity give
\[
\begin{aligned}
 q([X,Y])&=f(X)q(Y)-f(Y)q(X),\\
 f([X,Y])&=[f(X),f(Y)]-R^\nabla_o(q(X),q(Y)).
\end{aligned}
\]
The curvature is the obstruction to $(f,q)$ being an affine
representation.  For a Ricci-symmetric projectively flat connection with
$\gamma_o=(n-1)^{-1}\operatorname{Ric}^\nabla_o$, Shima removes this
obstruction by adjoining a central element $E$ and a vector $e_0$.
On $\widetilde V=V\oplus\R e_0$, the formulas are
\begin{equation}\label{eq:Shima-representation}
\begin{aligned}
 \widetilde f(X)v&=f(X)v-\gamma_o(q(X),v)e_0,
 &\widetilde f(X)e_0&=q(X),\\
 \widetilde f(E)&=\id_{\widetilde V},
 &\widetilde q(E)&=e_0 .
\end{aligned}
\end{equation}
It is the enlarged pair $(\widetilde f,\widetilde q)$ that is an affine
representation \cite[Theorem~1.1]{Shima1999}.

Mizuhara--Shima consider an invariant statistical structure of constant
affine curvature $\kappa\ne0$.  They realize it equivariantly as a
hypersurface in a homogeneous Hessian space
$(\widetilde M,\widetilde g,\widetilde D)$, with induced tensors
$(g,\nabla)$ \cite[Theorem~3]{MizuharaShima1999}.
Their theorem covers nondegenerate
metrics, both signs of $\kappa$, and general cubic forms.  In their convention the central fundamental field satisfies
\begin{equation}\label{eq:Shima-metric}
 \widetilde D_XE^*=-X,\qquad
 \widetilde g(E^*,E^*)=-\frac1\kappa,\qquad
 TM=(E^*)^\perp,\qquad \widetilde g|_{TM}=g.
\end{equation}

To identify its local tensor form, put $e=-E^*$ and
$\widetilde L=\widetilde D-\nabla^{\widetilde g}$.
The vector field $e$ is Killing, because the central action preserves
$\widetilde g$, and
\[
             \nabla^{\widetilde g}_X e
                    =X-\widetilde L_eX.
\]
The endomorphism on the right is self-adjoint by the Hessian condition;
the Killing equation makes the one on the left skew-adjoint.  Both
vanish:
\[
                 \nabla^{\widetilde g}e=0,\qquad
                 \widetilde L_e=\id.
\]
The metric consequently splits locally as
$-\kappa^{-1}dt^2+g$.  Metric associativity and
$\widetilde g(e,e)=-1/\kappa$ give
\[
                  \widetilde L_XY=K_XY-\kappa g(X,Y)e.
\]
These formulas coincide with \eqref{eq:intro-extension}, so the two
constructions agree locally, with unit convention $e=-E^*$.

In our problem every germ is homogeneous by
Remark~\ref{lem:global-symmetric-model}, so the comparison applies
throughout.  The proofs in this paper use only
Proposition~\ref{prop:signed-extension}, which does not assume
homogeneity and also gives uniqueness.

\subsection*{Declaration of generative AI and AI-assisted technologies in
the manuscript preparation process}
The main results and the method of proof were found by the author before
these tools were used.  As
the capabilities of generative AI tools improved rapidly during this
work, the author used ChatGPT (OpenAI) and Claude (Anthropic) to draft
and revise much of the text, including the abstract, the introduction and
many of the proofs, following the author's instructions; to propose
reorganizations of the exposition; and to check computations.  All
statements and proofs have been checked by the author, who takes full
responsibility for the content.

\end{document}